\documentclass[11pt]{amsart}
\usepackage[T1]{fontenc}
\usepackage{lmodern}
\usepackage{amssymb,mathtools}
\usepackage[margin=1.2in]{geometry}
\usepackage{microtype}
\usepackage{graphicx,etoolbox}
\usepackage{enumitem}
\usepackage{tikz}
\usepackage{float}
\usepackage[hidelinks]{hyperref}
\hypersetup{pdfauthor={Caius Folkerts},
  pdftitle={The Heine--Shephard problem}}

\makeatletter
\patchcmd{\@setauthors}{\MakeUppercase{\authors}}
  {\scalebox{.95}{\MakeUppercase{\authors}}}
  {}{\PackageWarning{preprint}{Author size unchanged}}
\makeatother

\makeatletter
\newcommand{\keepspace}[1]{\par\penalty-100\begingroup
  \setlength{\dimen@}{#1}\dimen@ii\pagegoal \advance\dimen@ii-\pagetotal
  \ifdim\dimen@>\dimen@ii \ifdim\dimen@ii>0pt \vfil\fi \break\fi\endgroup}
\makeatother

\newtheorem{theorem}{Theorem}[section]
\newtheorem{lemma}[theorem]{Lemma}
\newtheorem{proposition}[theorem]{Proposition}
\theoremstyle{definition}
\newtheorem{example}[theorem]{Example}
\newtheorem{question}[theorem]{Question}
\numberwithin{equation}{section}

\newcommand{\R}{\mathbb{R}}
\newcommand{\C}{\mathbb{C}}
\newcommand{\Q}{\mathbb{Q}}
\newcommand{\Z}{\mathbb{Z}}
\newcommand{\E}{\mathbb{E}}
\newcommand{\Vol}{\operatorname{Vol}}
\newcommand{\Vnd}[2]{\mathcal{V}_{#1,#2}}
\newcommand{\Cnd}[2]{\mathcal{C}_{#1,#2}}
\newcommand{\cube}{C}
\newcommand{\eps}{\varepsilon}
\newcommand{\sgn}{\operatorname{sgn}}
\newcommand{\one}{\mathbf{1}}
\newcommand{\dist}{\operatorname{dist}}
\newcommand{\conv}{\operatorname{conv}}

\newcommand{\art}[1]{\textit{#1}}

\title{The Heine--Shephard problem}
\author{Caius Folkerts}
\address{Caius Folkerts}
\email{caiusdfolkerts@gmail.com}
\date{}

\begin{document}
\begin{abstract}
We describe the polynomials that arise as volume polynomials (or equivalently, the numbers that arise as mixed volumes) of $n$ convex sets in $\R^d$.  This resolves the Heine--Shephard problem, a classical problem in convex geometry.  In the plane, we prove that every volume polynomial is realised by polygons with at most $\binom{n+2}{2}$ total edge directions.  In general, we show that the set of volume polynomials is semialgebraic if and only if $n \leq 2$ or $d \leq 2$.  For all $n$ and $d$, we construct a computable sequence of quadratic inequalities that describes the volume polynomials.
\end{abstract}
\maketitle

\section{Introduction}\label{sec:intro}

Let $K_1,\dots,K_n$ be non-empty compact convex sets in $\R^d$.  A fundamental theorem of Minkowski \cite{minkowski} is that the volume of $x_1 K_1 + \dots + x_n K_n$ is a homogeneous polynomial of degree $d$ in the variables $x_1,\dots,x_n \geq 0$, thus
\begin{equation}\label{mink}
 \Vol_d(x_1 K_1 + \dots + x_n K_n) = \sum_{i_1,\dots,i_d=1}^n V_d(K_{i_1},\dots,K_{i_d})\, x_{i_1} \cdots x_{i_d}
\end{equation}
for some non-negative coefficients $V_d(K_{i_1},\dots,K_{i_d})$, symmetric in $i_1,\dots,i_d$, which are known as the \emph{mixed volumes} of the $K_i$.  The polynomial \eqref{mink} is called the \emph{volume polynomial} of the $K_i$.  Let $\Vnd{n}{d}$ denote the set of all volume polynomials of $n$ convex sets in $\R^d$.  The \emph{Heine--Shephard problem} asks for a description of $\Vnd{n}{d}$, or equivalently for a complete system of inequalities between the mixed volumes of $n$ convex sets in $\R^d$.  (The study of complete systems of inequalities between geometric quantities goes back to Blaschke \cite{blaschke}, and was later taken up by Santal\'o \cite{santalo}.)

Mixed volumes are central objects in convex geometry (see e.g.\ \cite{schneider}), and generalise many familiar geometric quantities; for instance, if $A$ is a convex body in $\R^3$ and $B$ is the unit ball, then $3 V_3(A,A,B)$ is the surface area of $A$.  Mixed volumes also have a number of applications outside of convex geometry.  Most famously, the Bernstein--Kushnirenko theorem \cite{bernstein, kushnirenko} asserts that a generic system of $d$ polynomial equations in $d$ variables has $d!\, V_d(P_1,\dots,P_d)$ solutions in $(\C^*)^d$, where $P_1,\dots,P_d$ are certain lattice polytopes associated to the equations.  There have also been several applications to combinatorics, notably to the enumeration of bases of regular matroids, and of linear extensions of partially ordered sets \cite{stanley}.

The most important inequality between mixed volumes is the \emph{Alexandrov--Fenchel inequality}
\begin{equation}\label{AF}
 V_d(A,B,K_3,\dots,K_d)^2 \geq V_d(A,A,K_3,\dots,K_d)\, V_d(B,B,K_3,\dots,K_d),
\end{equation}
which holds for all convex sets $A, B, K_3, \dots, K_d$ in $\R^d$.  This deep result was first proven by Minkowski \cite{minkowski} in 1903 in the case $d = 3$, and then by Alexandrov \cite{alexandrov} in 1937 in full generality.  (Fenchel \cite{fenchel} had independently announced a proof in the previous year.)  It subsumes many classical geometric inequalities as special cases, including the Brunn--Minkowski and isoperimetric inequalities; see e.g.\ \cite[\S 7.4]{schneider}.  It is also the main ingredient in the work of Stanley \cite{stanley} proving log-concavity in the two enumeration problems mentioned above.

By applying \eqref{AF} to various non-negative linear combinations of the $K_i$, one can deduce many further inequalities between the mixed volumes of $K_1,\dots,K_n$ (see e.g.\ \cite{shephard, vanhandel}).  These inequalities are sometimes loosely referred to in the literature as the ``known inequalities'' (see, e.g., \cite{heine, menges, shephard}).  A natural question is whether the known inequalities are sufficient to describe $\Vnd{n}{d}$, as is true in the two classical situations studied by Heine and Shephard:

\begin{theorem}[Classical results]\label{thm:classical}\
\begin{enumerate}[label=\textup{(\roman*)}]
\item \textup{(Heine \cite{heine})} A symmetric $3 \times 3$ matrix is of the form $(V_2(K_i,K_j))_{1 \leq i,j \leq 3}$ for some convex sets $K_1, K_2, K_3$ in the plane if and only if it has non-negative entries and at most one positive eigenvalue.
\item \textup{(Shephard \cite{shephard})} A sequence $a_0,\dots,a_d$ of non-negative reals is the sequence of mixed volumes of two convex sets in $\R^d$ if and only if it is log-concave and has no internal zeroes.
\end{enumerate}
\end{theorem}

(According to Heine \cite[p.~117]{heine}, part (i) had already been proven by G.~Kittler in a 1932 examination thesis at Greifswald.)  Shephard's proof of (ii) shows moreover that any two convex sets in $\R^d$ can be replaced by two (possibly degenerate) simplices with the same mixed volumes; see also \cite{hhs}.

On the other hand, the known inequalities are not sufficient in general.  In \cite{heine}, Heine constructed a quadratic form in four variables that satisfies all of the known inequalities, but is not the volume polynomial of four convex sets in the plane, and Shephard in \cite{shephard} later extended this construction to $d+2$ convex sets in $\R^d$ for any $d \geq 2$.  However, this left open already the case of three convex sets in $\R^d$ for $d \geq 3$.

It is convenient to phrase these results in the language of \emph{Lorentzian polynomials}, introduced by Br\"and\'en and Huh \cite{bh}.  We will not give the definition of a Lorentzian polynomial here (instead, we refer the reader to \cite{bh}), but note that a quadratic form is Lorentzian if and only if its coefficients are non-negative and its matrix has at most one positive eigenvalue.  A basic result from \cite[Theorem 4.1]{bh} is that every volume polynomial is Lorentzian, which is a consequence of the Alexandrov--Fenchel inequality.  Conversely, Theorem~\ref{thm:classical}(i) shows that every Lorentzian quadratic form in three variables is a volume polynomial, and it was later conjectured by Gurvits \cite{gurvits}\footnote{Strictly speaking, Gurvits' conjecture in \cite{gurvits} was phrased in terms of strongly log-concave polynomials, but for homogeneous polynomials this property is equivalent to the Lorentzian property \cite[Theorem 2.30]{bh}.} that the same is true in higher degree.  Unfortunately, this conjecture has since been disproven by Br\"and\'en and Huh, who constructed a Lorentzian cubic in three variables that is not a volume polynomial \cite[footnote 15]{bh}.  Combining this example with the classical results of Shephard, Menges \cite[Theorem 3.2]{menges} showed that for $n, d \geq 2$, the Lorentzian polynomials of degree $d$ in $n$ variables are all volume polynomials if and only if $n = 2$ or $(n,d) = (3,2)$.  Thus the Lorentzian property is only sufficient in the cases already covered by the classical work in Theorem~\ref{thm:classical}.  See also \cite{abs, adrs, advs, as, aszonoid} for some other recent work on the Heine--Shephard problem.

It is known that the set of Lorentzian polynomials of degree $d$ in $n$ variables is \emph{semialgebraic} \cite[Theorem 2.25]{bh}, i.e., it can be described by a finite Boolean combination of polynomial inequalities in the coefficients.  A basic question concerning the Heine--Shephard problem is then whether the same is true of $\Vnd{n}{d}$ (this question was raised explicitly by Averkov, Borger, and Soprunov \cite[Problem 6.3]{abs}).  Our first main result is to answer this question completely:

\begin{theorem}[Semialgebraicity]\label{thm:semialg}  The set $\Vnd{n}{d}$ is semialgebraic if and only if $n \leq 2$ or $d \leq 2$.
\end{theorem}

Informally, Theorem~\ref{thm:semialg} says that when $n, d \geq 3$, the mixed volumes of $n$ convex sets in $\R^d$ cannot be described by any finite system of polynomial inequalities.  This is a surprising result, and is in sharp contrast with the situation for Lorentzian polynomials.  Thus for instance $\Vnd{4}{2}$ is semialgebraic, but $\Vnd{3}{3}$ is not.

We will give a small example to demonstrate the failure of semialgebraicity in Theorem~\ref{thm:semialg}.  Consider a $1 \times 2$ rectangle and two unit squares in the three coordinate planes of $\R^3$, with the volume polynomial $(x+z)(2x+y)(y+z)$, and perturb this polynomial to
\[ F_{u,b} := u x^2 (y+z) + b \bigl( y^2 (x+z) + z^2 (2x+y) \bigr) + 3xyz \]
for parameters $u, b > 0$ (thus the original polynomial is the case $u = 2$, $b = 1$).  It is easy to check (see Section~\ref{sec:space}) that $F_{u,b}$ is Lorentzian if and only if $b \leq 1$ and $u + b \leq 3$, so that lowering $b$ to $1 - \lambda$ leaves room to raise $u$ to $2 + \lambda$.  For volume polynomials there is much less room, and in Theorem~\ref{thm:log} we show that $u$ can only be raised to
\[ 2 + O\Bigl( \lambda^2 \log \frac{1}{\lambda} \Bigr), \]
and that this is sharp up to constants.  The logarithmic factor here shows that $\Vnd{3}{3}$ is not semialgebraic (since semialgebraic functions of one variable behave like a power of the variable near zero).

In the planar case $d = 2$, Theorem~\ref{thm:semialg} shows that $\Vnd{n}{2}$ can be described by a finite Boolean combination of polynomial inequalities for all $n$.  There is a long history of partial results on this case of the Heine--Shephard problem, beginning with the work of Heine \cite{heine} in 1938 (see \cite{shephard, as} for subsequent developments, and \cite{gs, ss} for a discrete analogue involving lattice polygons).  Our second main result settles this case completely, by giving an explicit finite description of $\Vnd{n}{2}$ for every $n$:

\begin{theorem}[Heine--Shephard problem, planar case]\label{thm:planar}  Let $B$ be a symmetric $n \times n$ matrix of rank $r \geq 1$.  Then $B$ is of the form $(V_2(K_i,K_j))_{1 \leq i,j \leq n}$ for some convex sets $K_1,\dots,K_n$ in the plane if and only if it is of this form for some (possibly degenerate) polygons $K_1,\dots,K_n$ with at most $\binom{r+2}{2}$ oriented edge directions in total.
\end{theorem}

This can be viewed as a planar analogue of the reduction to simplices in Shephard's theorem, and implies semialgebraicity of $\Vnd{n}{2}$ by the Tarski--Seidenberg theorem.  In fact, we can describe the matrices $B$ in Theorem~\ref{thm:planar} explicitly as the set of matrices that admit a certain factorisation which we will call an \emph{ordered Gram factorisation} (see Theorem~\ref{thm:gram}).

\medskip

We now turn to the full Heine--Shephard problem, which has sometimes been called \emph{Alexandrov's problem} in parts of the literature (see \cite[\S 2.2]{huh}).  In view of Theorem~\ref{thm:semialg}, when $n, d \geq 3$ any complete system of polynomial inequalities between mixed volumes must be infinite.  In this paper we construct such a system for all $n$ and $d$, in which all of the inequalities are quadratic (apart from the non-negativity of the mixed volumes).  This resolves the Heine--Shephard problem in the remaining cases $n, d \geq 3$.  The third main result of this paper is thus as follows:

\begin{theorem}[Heine--Shephard problem, general case]\label{thm:general}  Let $n, d \geq 2$.  Then one can effectively construct a sequence $Q_1, Q_2, \dots$ of quadratic forms with rational coefficients, such that the following holds for any homogeneous polynomial $F(x) = \sum_\alpha c_\alpha x^\alpha$ of degree $d$ in $n$ variables with non-negative coefficients $c = (c_\alpha)$.
\begin{enumerate}[label=\textup{(\roman*)}]
\item \textup{(Qualitative version)} $F$ lies in $\Vnd{n}{d}$ if and only if $Q_j(c) \geq 0$ for all $j \geq 1$.
\item \textup{(Quantitative version)} For every integer $s \geq 1$ there is a computable $N_s$ such that, if $\sum_\alpha c_\alpha = 1$ and $Q_j(c) \geq 0$ for all $1 \leq j \leq N_s$, then $F$ lies within $C_d/s$ of $\Vnd{n}{d}$ in the $\ell^1$ norm, where $C_d$ depends only on $d$.
\end{enumerate}
\end{theorem}

It is worth stressing that the sequence $Q_1, Q_2, \dots$ is explicit (the existence of a sequence satisfying (i) can be seen easily from the closedness of $\Vnd{n}{d}$).

Combining the above results with the classical results in Theorem~\ref{thm:classical}, we arrive at the following resolution of the Heine--Shephard problem.

\begin{theorem}[Full Heine--Shephard problem]\label{thm:full}  Let $n, d \geq 2$.
\begin{enumerate}[label=\textup{(\roman*)}]
\item \textup{(Two sets)} $\Vnd{2}{d}$ is described by the finitely many inequalities in Theorem~\ref{thm:classical}(ii).
\item \textup{(Sets in the plane)} $\Vnd{n}{2}$ is semialgebraic, and every polynomial in $\Vnd{n}{2}$ is the volume polynomial of $n$ polygons with at most $\binom{n+2}{2}$ oriented edge directions in total.
\item \textup{(General case)} If $n, d \geq 3$, then $\Vnd{n}{d}$ is not semialgebraic.  However, $\Vnd{n}{d}$ is described by the explicit sequence of quadratic inequalities in Theorem~\ref{thm:general}, together with the non-negativity of the coefficients.
\end{enumerate}
\end{theorem}

The description in (iii) cannot be made algorithmic in general, and we prove in Section~\ref{sec:undecidable} (Theorem~\ref{thm:undecidable}) that the membership problem for $\Vnd{n}{d}$ is undecidable for all $n \geq 25$ and $d \geq 3$, i.e., there is no algorithm which decides whether a given polynomial with rational coefficients lies in $\Vnd{n}{d}$.  We would like to know the smallest $n$ for which this holds when $d = 3$ (this number lies between $3$ and $17$; see Question~\ref{q:least}).

Our paper is organised as follows.  In Section~\ref{sec:prelim}, we recall some basic facts about mixed volumes, and introduce our notation.  In Section~\ref{sec:plane}, we study sets in the plane, and prove the planar case (Theorem~\ref{thm:planar}) by means of the ordered Gram factorisation (Theorem~\ref{thm:gram}).  In Section~\ref{sec:space}, we prove Theorem~\ref{thm:semialg}.  In the key Section~\ref{sec:general}, we compare convex sets with polytopes, and use this comparison to prove the general case (Theorem~\ref{thm:general}).  Finally, in Section~\ref{sec:undecidable} we prove the undecidability result (Theorem~\ref{thm:undecidable}).

\patchcmd{\section}{.7\linespacing}{1.15\linespacing}
  {}{\PackageWarning{preprint}{Section spacing unchanged}}
\section{Notation and preliminaries}\label{sec:prelim}

The basic facts about mixed volumes used below can be found in \cite[Chapter 5]{schneider}.

Throughout this paper, $n$ and $d$ are positive integers.  By a \emph{convex set} we mean a non-empty compact convex subset of $\R^d$.  Note that such sets (and in particular polytopes and polygons) are allowed to have empty interior, and points and line segments will play an important role in our arguments.  The dimension $\dim K$ of a convex set $K$ is the dimension of its affine span.  We write $|K|$ for the volume $\Vol_d(K)$ of $K$ (or its volume in a lower-dimensional subspace, if $K$ is known to lie in one; thus $|K|$ is the area of a planar set $K$ in $\R^3$, etc.), and define
\[ h_K(u) := \max_{x \in K} u \cdot x \]
as its support function.  The support function is additive, in the sense that $h_{\lambda K + \mu L} = \lambda h_K + \mu h_L$ for $\lambda,\mu \geq 0$, and it determines $K$.  The \emph{width} of $K$ in the direction $u$ is $h_K(u) + h_K(-u)$.

We also use the asymptotic notation $X \ll Y$, $Y \gg X$, or $X = O(Y)$ to mean that $|X| \leq CY$ for an absolute constant $C$, and write $X \asymp Y$ if $X \ll Y \ll X$.  If the constant is allowed to depend on a parameter, we indicate this by a subscript, thus $X = O_R(Y)$ means that $|X| \leq C_R Y$ for some $C_R$ depending on $R$.

The mixed volumes $V_d(K_1,\dots,K_d)$ defined in \eqref{mink} are symmetric, non-negative, multilinear with respect to Minkowski sums, monotone in each argument, and continuous in the Hausdorff metric, with $V_d(K,\dots,K) = |K|$.  We write $K[j]$ for $j$ copies of $K$, thus $V_3(K[2],L) = V_3(K,K,L)$.  The simplest mixed volumes to compute are those of line segments, for which
\[ d!\, V_d\bigl([0,v_1],\dots,[0,v_d]\bigr) = |\det(v_1,\dots,v_d)| \]
for any $v_1,\dots,v_d \in \R^d$.  In the plane, $V_2(K,L)$ is called the \emph{mixed area} of $K$ and $L$, and \eqref{AF} becomes \emph{Minkowski's inequality} $V_2(K,L)^2 \geq |K|\,|L|$.  We will also need the equality case of this inequality \cite[\S 7.2]{schneider}, which states that if $|K| = |L| = V_2(K,L) > 0$, then $K$ and $L$ are translates of each other.

For a tuple $\alpha = (\alpha_1,\dots,\alpha_n)$ of natural numbers, we write $|\alpha| := \alpha_1 + \dots + \alpha_n$, $\alpha! := \alpha_1! \cdots \alpha_n!$, and $x^\alpha := x_1^{\alpha_1} \cdots x_n^{\alpha_n}$.  Collecting terms in \eqref{mink}, the volume polynomial of $K_1,\dots,K_n$ is
\[ F_K(x) := |x_1 K_1 + \dots + x_n K_n| = \sum_{|\alpha|=d} c_\alpha x^\alpha, \qquad c_\alpha := \frac{d!}{\alpha!}\, V_d\bigl(K_1[\alpha_1],\dots,K_n[\alpha_n]\bigr). \]
If $F = F_K$, we say that $K_1,\dots,K_n$ \emph{realise} $F$.  We identify $F$ with its vector of coefficients $c = (c_\alpha)_{|\alpha|=d}$, so that $\Vnd{n}{d}$ becomes a subset of a finite-dimensional space where we use the $\ell^1$ norm.  We write
\[ S(c) := \sum_{|\alpha|=d} c_\alpha = F(1,\dots,1) \]
for the sum of the coefficients, so that $S(c) = |K_1 + \dots + K_n|$ when $F = F_K$, and we let $\Cnd{n}{d} := \{ c \in \Vnd{n}{d} : S(c) = 1 \}$.

Let $F \in \Vnd{n}{d}$ be realised by $K_1,\dots,K_n$.  We use three operations on the sets $K_i$ throughout this paper.  First, we can translate each $K_i$ separately (which does not change $F$) or we can apply a linear map $T$ to all of the $K_i$ (which multiplies $F$ by $|\det T|$).  Since dilations are linear maps, $\Vnd{n}{d}$ is a cone.  Second, we can replace the $K_i$ by the sets $\sum_i X_{ij} K_i$ for $1 \leq j \leq m$, where $X = (X_{ij})$ is an $n \times m$ matrix with non-negative entries.  This replaces $F$ by the polynomial $F(Xy)$ in $\Vnd{m}{d}$.  Note that this includes permuting or identifying variables, setting a variable to zero (which deletes a set), and adding a dummy variable (which adds a point).  Third, if $G \in \Vnd{n}{d'}$ is realised by $L_1,\dots,L_n$, we can replace the $K_i$ by the products $K_i \times L_i$, which replaces $F$ by the product $FG$ in $\Vnd{n}{d+d'}$.  For example, the cubic $(x+z)(2x+y)(y+z)$ from the introduction is a product of three volume polynomials of intervals.

To measure the size of a convex set $K$, we use the sum $W(K)$ of its $d$ coordinate widths.  Since widths are additive with respect to Minkowski sums, so is $W$.  Note that if $0 \in K$, then $K \subseteq W(K) \cube$, where $\cube := [-1,1]^d$.  After a suitable normalisation, the following lemma gives an inclusion in the other direction:

\begin{lemma}[Normalisation]\label{lem:normal}  Let $K_1,\dots,K_n$ be convex sets in $\R^d$ whose sum $K := K_1 + \dots + K_n$ is full-dimensional.  After translating each $K_i$ separately and applying a common volume-preserving linear map, we can assume that
\begin{equation}\label{normal}
 0 \in K_i \text{ for all } i, \qquad W(K)\, \cube \subseteq 4d^2 K.
\end{equation}
\end{lemma}

\begin{proof}  Let $\Sigma \subseteq K$ be a simplex of maximal volume, and write this volume as $a^d/d!$.  After a translation and a volume-preserving linear map, $\Sigma$ has vertices $0, ae_1,\dots,ae_d$.  If $p \in K$, then replacing the vertex $ae_j$ of $\Sigma$ by $p$ gives a simplex in $K$ of volume $a^{d-1}|p_j|/d!$, hence $|p_j| \leq a$ by maximality.  Thus $K \subseteq a \cube$, and $W(K) \leq 2da$.  On the other hand, $\Sigma$ contains the cube $[0,a/d]^d$, which is a translate of $\frac{a}{2d} \cube$.  Write the centre of this cube as $p_1 + \dots + p_n$ with $p_i \in K_i$, and translate each $K_i$ by $-p_i$.  Then $0 \in K_i$ for all $i$ and $\frac{a}{2d} \cube \subseteq K$, hence $W(K)\, \cube \subseteq 2da\, \cube \subseteq 4d^2 K$.
\end{proof}

In other words, $K$ is comparable to a cube and each $K_i$ sits inside this cube.  If $|K| = 1$, then taking volumes in \eqref{normal} gives $W(K) \leq 2d^2$, hence every $K_i$ lies in the box $2d^2 \cube$.  Since mixed volumes are continuous in the Hausdorff metric, the Blaschke selection theorem then shows that $\Cnd{n}{d}$ is compact (cf.\ \cite{macbeath}).  Thus the cone $\Vnd{n}{d}$ is closed.

If a non-zero $F$ is realised by $K_1,\dots,K_n$, then $\dim K_i$ is the degree of $F$ in the variable $x_i$.  This is essentially \cite[Proposition 1.1(d)]{menges}, and follows from the next lemma.

\begin{lemma}[Degree equals dimension]\label{lem:degree}  Let $A, B$ be convex sets in $\R^d$ with $A + B$ full-dimensional.  Then the polynomial $s \mapsto |sA+B|$ has degree $\dim A$.
\end{lemma}

\begin{proof}  Let $j := \dim A$.  After a translation, $A$ spans a $j$-dimensional subspace $U$.  Let $\pi$ be the orthogonal projection onto $U^\perp$.  For $s \geq 1$, each point of $sA+B$ has a component in $U$ of size $O(s)$ and a component in $U^\perp$ lying in the bounded set $\pi(B)$, hence $|sA+B| = O(s^j)$ (the implied constants depend on $A$ and $B$).  Conversely, $A$ contains a $j$-dimensional simplex $\Sigma'$.  Since $\pi(B) = \pi(A+B)$ is full-dimensional in $U^\perp$, $B$ contains a $(d-j)$-dimensional simplex $\Sigma$ on which $\pi$ is injective.  Each fibre of $s\Sigma' + \Sigma$ over a point of $\pi(\Sigma)$ contains a translate of $s\Sigma'$, hence $|sA+B| \geq s^j |\Sigma'|\,|\pi(\Sigma)|$ by Fubini's theorem.  Since $|sA+B|$ is a polynomial in $s$, it has degree $j$.
\end{proof}

We will usually apply this lemma to several variables at once.  Let a non-zero $F$ be realised by $K_1,\dots,K_n$, and let $I \subseteq \{1,\dots,n\}$.  Apply the lemma to $A := \sum_{i \in I} K_i$ and $B := \sum_{i \notin I} K_i$.  Since the coefficients of $F$ are non-negative, there is no cancellation, hence $\dim A$ is the largest total degree in the variables $x_i$, $i \in I$, of a monomial of $F$.  For example, suppose that a cubic in $x,y,z$ contains none of the monomials $x^3,y^3,z^3$ but all six monomials of the form $x^2y$.  Then the three sets in any realisation will be planar, and no two of their planes will be parallel.  Notice that this is the case for the polynomials $F_{u,b}$ from the introduction.

Finally, we state Shephard's theorem \cite[Theorem 4]{shephard} (Theorem~\ref{thm:classical}(ii) in this paper) in the form given in \cite[Lemma 2.1 and its proof]{hhs}.

\begin{theorem}[Shephard's theorem]\label{thm:shephard}  The polynomial $F(x,y) = \sum_{i=0}^d \binom{d}{i} a_i x^{d-i} y^i$ lies in $\Vnd{2}{d}$ if and only if $a_i \geq 0$ for all $0 \leq i \leq d$, and
\[ a_i a_j \geq a_{i-1} a_{j+1} \quad \text{whenever } 1 \leq i \leq j \leq d-1. \]
Furthermore, every such polynomial is realised by two (possibly degenerate) simplices.
\end{theorem}

Here the cases $i=j$ say that the sequence $a_0,\dots,a_d$ is log-concave.  For such a sequence, the remaining cases hold if and only if there are no internal zeroes.

\section{Convex sets in the plane}\label{sec:plane}

In this section we will prove Theorem~\ref{thm:planar}.  By \eqref{mink}, the volume polynomial of convex sets $K_1,\dots,K_n$ in the plane is the quadratic form $x^T B x$, where $B = (V_2(K_i,K_j))_{1 \leq i,j \leq n}$.  We refer to any matrix $B$ that arises in this way as a \emph{mixed-area matrix}.  We will deduce Theorem~\ref{thm:planar} from the following theorem describing these matrices.

\begin{theorem}[Ordered Gram factorisation]\label{thm:gram}  Let $B$ be a non-zero real symmetric $n \times n$ matrix of rank $r$.  Then $B$ is a mixed-area matrix if and only if there exist an integer $N \geq 1$, vectors $m \in \R^n_{\geq 0}$ and $v_1,\dots,v_N \in \R^n$, and reals $h_1,\dots,h_N > 0$ with $h_1^2 + \dots + h_N^2 = 1$, satisfying the following properties (with all vector inequalities understood coordinatewise):
\begin{enumerate}[label=\textup{(\roman*)}]
\item \textup{(Factorisation)}
\begin{equation}\label{gram}
 4B = m m^T - \sum_{k=1}^N v_k v_k^T.
\end{equation}
\item \textup{(Bounds and mean)}
\begin{equation}\label{bounds}
 - h_k m \leq v_k \leq h_k m \ \text{ for all } 1 \leq k \leq N, \qquad \sum_{k=1}^N h_k v_k = \delta m \ \text{ for some } \delta \in [-1,1].
\end{equation}
\item \textup{(Ordering)} The sequence $v_1/h_1, \dots, v_N/h_N$ can be split into two consecutive (possibly empty) sequences, each of which is non-decreasing.
\end{enumerate}
Furthermore, one can take $N \leq \binom{r+2}{2} - 2$; and if \textup{(i)--(iii)} hold for some $N$, then $B$ is the mixed-area matrix of polygons with at most $N+2$ oriented edge directions in total.
\end{theorem}

Here the edges of a polygon are directed counterclockwise, and a line segment is counted as a polygon with two oppositely directed edges.  We call a factorisation \eqref{gram} satisfying (ii) and (iii) an \emph{ordered Gram factorisation} of $B$.

Property (i) is closely related to the Lorentzian condition.  Recall that the quadratic form $x^T B x$ is Lorentzian if and only if $B$ has non-negative entries and at most one positive eigenvalue.  One can check that a symmetric matrix $B$ with non-negative entries has at most one positive eigenvalue if and only if it has a factorisation \eqref{gram} with $m \in \R^n_{\geq 0}$ (for the ``only if'' direction, take $m$ to be a multiple of a non-negative eigenvector for the largest eigenvalue).  Thus, for matrices with non-negative entries, property (i) says that $x^T B x$ is Lorentzian, while properties (ii) and (iii) are additional conditions.  (We will see the importance of property (iii) in Example~\ref{ex:four}.)

Informally, one can think of $m$ as the vector of horizontal widths of the polygons, and of each index $k$ as a gap between two consecutive slopes of edges, with $h_k^2$ measuring the size of this gap.  The vector $v_k/h_k$ then describes where on each polygon the slope crosses this gap (the bounds in (ii) assert that this point lies between the two ends of the polygon).  The two sequences in (iii) correspond to the lower and upper halves of the boundary, and the ordering reflects the fact that the slope is monotone along each half.

Before proving it, let us assume Theorem~\ref{thm:gram} and derive some consequences.  Theorem~\ref{thm:planar} is immediate, since $N + 2 \leq \binom{r+2}{2}$.  We also claim that $\Vnd{n}{2}$ is semialgebraic.  We only need to consider $N \leq \binom{n+2}{2}-2$ (since $r \leq n$), and once $N$ and the lengths of the two sequences in (iii) are fixed, properties (i)--(iii) are polynomial equations and inequalities in $B, m, v_k, h_k, \delta$ with rational coefficients (the ordering can be written as $h_l v_k \leq h_k v_l$).  The claim follows from the Tarski--Seidenberg theorem \cite{tarski,seidenberg,bcr} that a projection of a semialgebraic set is semialgebraic (and we see that $\Vnd{n}{2}$ is even defined over $\Q$).  Together with Theorem~\ref{thm:shephard} (and the trivial cases $n = 1$, $d = 1$ and $B = 0$), this proves the ``if'' direction of Theorem~\ref{thm:semialg}, as well as Theorem~\ref{thm:full}(ii).

Since $\Vnd{n}{2}$ is closed, we can also determine whether the set of all tuples $(V_2(K_i,K_j))_{1 \leq i < j \leq n}$ of off-diagonal mixed areas is closed (this was a question of Averkov and Soprunov \cite[\S 7]{as}).  We claim that it is.  Suppose that $K_1,\dots,K_n$ vary along a sequence for which the mixed areas $b_{ij} := V_2(K_i,K_j)$ converge for all $i < j$.  If the areas $|K_i|$ remain bounded, then after passing to a subsequence the full mixed-area matrices converge, and the claim follows since $\Vnd{n}{2}$ is closed.  The off-diagonal mixed areas do not control the areas $|K_i|$, however, so we also need to consider the case when (after relabelling and passing to a subsequence) $|K_1| \to \infty$.  In this case Minkowski's inequality gives
\[ |K_1|\, |K_2 + \dots + K_n| \leq V_2(K_1, K_2 + \dots + K_n)^2 = \bigl( b_{12} + \dots + b_{1n} \bigr)^2, \]
so that $|K_2 + \dots + K_n| \to 0$, and thus $b_{ij} \to 0$ for $2 \leq i < j \leq n$.  The limit is then attained by a horizontal unit segment $K_1$, together with vertical segments $K_j$ of length $2 \lim b_{1j}$ for $j \geq 2$.

\medskip

We now embark on the proof of Theorem~\ref{thm:gram}.  The main step is to reduce the number of edge directions of polygons $K_1,\dots,K_n$ that realise $B$.  Averkov and Soprunov \cite[\S 7]{as} showed how to do this for one polygon at a time, using Carath\'eodory's theorem.  Their argument preserves the off-diagonal entries of $B$, but not the areas $|K_i|$, which depend quadratically on $K_i$.  The key observation is that if we vary all of the polygons at once, changing the slopes of their edges but not the horizontal components, then every area and mixed area is a \emph{linear} function of the gaps between consecutive slopes (Proposition~\ref{prop:gaps}).  Thus Carath\'eodory's theorem can be applied to all of the entries of $B$ simultaneously.

We begin with a geometric interpretation of the kernel of a mixed-area matrix.  Informally, we show that the kernel records all the linear relations between the sets $K_1,\dots,K_n$, up to translation.  This will allow us to bound $N$ in terms of the rank of $B$, and will also play an important role in Section~\ref{sec:undecidable}.

\begin{lemma}[Kernel]\label{lem:kernel}  Let $B \neq 0$ be the mixed-area matrix of $K_1,\dots,K_n$.  Then $B$ has a single positive eigenvalue, and a vector $z \in \R^n$ lies in the kernel of $B$ if and only if
\[ \sum_{i: z_i > 0} z_i K_i \quad \text{and} \quad \sum_{i: z_i < 0} (-z_i) K_i \]
are translates of each other.
\end{lemma}

\begin{proof}  Write $F(x) := x^T B x$, $e := (1,\dots,1)$, and $S := K_1 + \dots + K_n$, so that $|S| = F(e) > 0$.  Let $z \in \R^n$ be such that $z^T B e = 0$.  For $\eps > 0$ small enough, the set $S_\eps := \sum_i (1 + \eps z_i) K_i$ is well defined, and by bilinearity
\[ V_2(S,S_\eps) = F(e) + \eps z^T B e = F(e), \qquad |S_\eps| = F(e + \eps z) = F(e) + \eps^2 F(z). \]
By Minkowski's inequality, $V_2(S,S_\eps)^2 \geq |S|\,|S_\eps|$, and hence $F(z) \leq 0$.  Since $F$ is non-positive on a hyperplane and positive at $e$, we see that $B$ has a single positive eigenvalue.

Now suppose that $Bz = 0$.  Then $F(z) = 0$, and hence $|S| = |S_\eps| = V_2(S,S_\eps) > 0$.  By the equality case of Minkowski's inequality, $S_\eps$ is a translate of $S$.  Taking support functions, we see that $\sum_i z_i h_{K_i}$ is a linear function, and the claim follows after moving the terms with $z_i < 0$ to the other side.  The converse follows immediately from the linearity of mixed area.
\end{proof}

\begin{figure}[t]
\centering
\begin{tikzpicture}[scale=1.15,>=stealth]
\coordinate (A) at (0,0); \coordinate (B) at (1.2,-0.6); \coordinate (Cc) at (2.6,-0.6); \coordinate (D) at (4,0.5); \coordinate (E) at (1.5,1.2);
\fill[gray!12] (A)--(B)--(Cc)--(D)--(E)--cycle;
\draw[very thick] (A)--(B)--(Cc)--(D);
\draw[thick,dashed] (A)--(E)--(D);
\foreach \p in {A,B,Cc,D,E} \fill (\p) circle (1.1pt);
\node[anchor=north east,fill=white,inner sep=1.5pt] at (0.6,-0.4) {\small $a_0(1,s_0)$};
\node[below] at (1.9,-0.6) {\small $a_1(1,s_1)$};
\node[anchor=north west,fill=white,inner sep=1.5pt] at (3.42,-0.12) {\small $a_2(1,s_2)$};
\node[anchor=south east] at (0.72,0.66) {\small $b_0(1,t_0)$};
\node[anchor=south west] at (2.8,0.9) {\small $b_1(1,t_1)$};
\draw[|<->|] (0,-1.25)--(4,-1.25); \node[below] at (2,-1.25) {\small $w$};

\node at (2.05,0.2) {$P$};
\end{tikzpicture}
\caption{A polygon $P$ with its lower chain (solid) and upper chain (dashed), both read from left to right.  The slopes $s_0 < s_1 < s_2$ increase along the lower chain, and the slopes $t_0 > t_1$ decrease along the upper chain.}\label{fig:chains}
\end{figure}
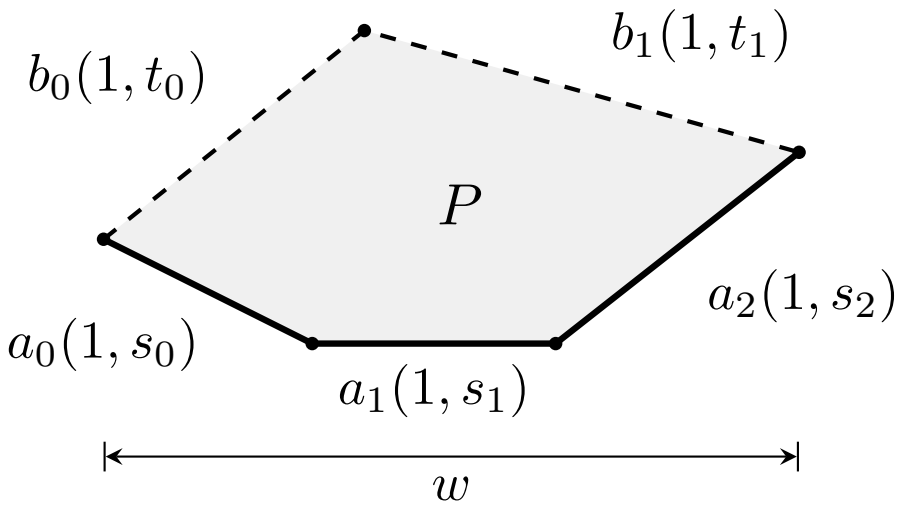

We now set up some notation for polygons.  Let $P$ be a polygon with no vertical edges, and let $w_P$ be its horizontal width.  The leftmost and rightmost vertices of $P$ divide its boundary into a \emph{lower chain} and an \emph{upper chain}.  We read both chains from left to right, so that each edge has the form $a(1,s)$ for some horizontal length $a>0$ and some slope $s$.  The slopes then increase along the lower chain and decrease along the upper chain (see Figure~\ref{fig:chains}).  For $u \in \R$, let $p_P(u)$ be the total horizontal length of the edges of the lower chain with slope at most $u$, and define $q_P(u)$ in the same way for the upper chain.  Thus $p_P$ and $q_P$ are non-decreasing step functions, which equal $0$ when $u$ is sufficiently negative and $w_P$ when $u$ is sufficiently positive.  (If $P$ is a point, then $w_P$, $p_P$, $q_P$ all vanish.)  We will usually drop the subscript $P$ for convenience.

The area of $P$ can be recovered from $w$, $p$ and $q$ by the following formula.  (In Section~\ref{sec:space} we will also need this formula for polygons with vertical edges, so we allow such edges here.  They are ignored when defining $p$ and $q$.)

\begin{lemma}[Area formula]\label{lem:area}  Let $P$ be a polygon of horizontal width $w$, and let $\ell$ be the total length of its vertical edges.  Then
\begin{equation}\label{area}
 2|P| = w\ell + \int_\R \bigl( p(u)(w-p(u)) + q(u)(w - q(u)) \bigr)\ du.
\end{equation}
\end{lemma}

\begin{proof}  After a translation, $P$ is the region between the graphs of two piecewise linear functions on $[0,w]$, a convex function $\varphi$ and a concave function $\psi$.  Then $p(u)$ is the measure of $\{ t : \varphi'(t) \leq u \}$, and thus $p(u)(w-p(u))$ is the measure of the set of pairs $(r,t)$ with $\varphi'(r) \leq u < \varphi'(t)$.  Since $\varphi'$ is non-decreasing, Fubini's theorem and an integration by parts give
\[ \int_\R p(w-p)\ du = \int_{0 < r < t < w} \bigl( \varphi'(t) - \varphi'(r) \bigr)\ dr\, dt = w \bigl( \varphi(0) + \varphi(w) \bigr) - 2 \int_0^w \varphi(t)\ dt. \]
Similarly, $\int_\R q(w-q)\ du = 2 \int_0^w \psi(t)\ dt - w ( \psi(0) + \psi(w) )$.  Since $|P| = \int_0^w (\psi(t) - \varphi(t))\ dt$ and $\ell = (\psi(0) - \varphi(0)) + (\psi(w) - \varphi(w))$, the claim follows by adding these two identities.
\end{proof}

A useful feature of $w$, $p$ and $q$ is that they are additive with respect to Minkowski sums.  The lower chain of $\lambda P + \mu P'$ consists of the edges of the lower chains of $\lambda P$ and $\mu P'$, sorted by slope, and similarly for the upper chain.  Thus
\begin{equation}\label{additive}
 w_{\lambda P + \mu P'} = \lambda w_P + \mu w_{P'}, \quad p_{\lambda P + \mu P'} = \lambda p_P + \mu p_{P'}, \quad q_{\lambda P+\mu P'} = \lambda q_P + \mu q_{P'}
\end{equation}
for all $\lambda,\mu \geq 0$.

Now let $K_1,\dots,K_n$ be polygons with no vertical edges, not all of which are points.  From now on we write $w \in \R^n_{\geq 0}$ for the vector of their horizontal widths, and $p(u), q(u) \in \R^n$ for the vectors with components $p_{K_i}(u)$ and $q_{K_i}(u)$.  Let $s_0 < \dots < s_L$ be the slopes that occur on the lower chains of the $K_i$, and let $t_0 > \dots > t_M$ be the slopes that occur on the upper chains.  We define the \emph{gaps} between consecutive slopes by
\[ g_k := s_k - s_{k-1} \ \ (1 \leq k \leq L), \qquad g'_k := t_{k-1} - t_k \ \ (1 \leq k \leq M), \]
and attach to each gap the vector
\[ z_k := p(u) \ \text{ for } s_{k-1} \leq u < s_k, \qquad z'_k := w - q(u) \ \text{ for } t_k \leq u < t_{k-1}. \]
In other words, the $i^{\mathrm{th}}$ component of $z_k$ is the horizontal distance travelled along the lower chain of $K_i$ (from left to right) before the slope jumps across the $k^{\mathrm{th}}$ gap, and similarly for $z'_k$ and the upper chain.  In particular,
\begin{equation}\label{order}
 0 \leq z_1 \leq \dots \leq z_L \leq w, \qquad 0 \leq z'_1 \leq \dots \leq z'_M \leq w.
\end{equation}
A \emph{gap datum} of length $N := L+M$ consists of a vector $w \in \R^n_{\geq 0}$ and pairs $(g_k,z_k)_{1 \leq k \leq L}$ and $(g'_k,z'_k)_{1 \leq k \leq M}$ with $g_k, g'_k > 0$ that satisfy \eqref{order}.  (We will often concatenate the two lists, writing $g_{L+k} := g'_k$ and $z_{L+k} := z'_k$.)  The following proposition shows that areas and mixed areas are linear in the gaps, and identifies the linear constraints that the gaps need to satisfy.

\keepspace{6\baselineskip}
\begin{proposition}[Parametrisation by gaps]\label{prop:gaps}  \ 
\begin{enumerate}[label=\textup{(\roman*)}]
\item If $K_1,\dots,K_n$ are polygons with no vertical edges, not all of which are points, then the gap datum $w$, $(g_k,z_k)_{1 \leq k \leq N}$ constructed above satisfies
\begin{equation}\label{gap-area}
 2 F_K(x) = \sum_{k=1}^N g_k\, (x \cdot z_k)\, (x \cdot (w - z_k)) \quad \text{and} \quad \sum_{k=1}^N g_k z_k = c w
\end{equation}
for all $x \in \R^n$ and some real $c$.
\item Conversely, if a gap datum $w$, $(g_k,z_k)_{1 \leq k \leq N}$ satisfies the second identity in \eqref{gap-area} for some real $c$, then there are polygons $K_1,\dots,K_n$ with at most $N+2$ oriented edge directions in total that satisfy the first identity in \eqref{gap-area}.
\end{enumerate}
\end{proposition}

Geometrically, the second identity in \eqref{gap-area} says that the two chains of each $K_i$ close up to form a polygon.

\begin{proof}  We begin with (i).  Let $x \geq 0$.  By \eqref{additive}, the polygon $x_1 K_1 + \dots + x_n K_n$ has width $x \cdot w$ and functions $x \cdot p$ and $x \cdot q$, so by Lemma~\ref{lem:area}
\[ 2 F_K(x) = \int_\R \bigl( (x \cdot p)(x \cdot (w - p)) + (x \cdot q)(x \cdot (w - q)) \bigr)\ du. \]
The function $p$ is equal to $z_k$ on $[s_{k-1},s_k)$, and to $0$ or $w$ outside of $[s_0,s_L)$, so that only the gaps contribute to the integral.  The same is true for $w-q$ and the upper chain.  This gives the first identity for $x \geq 0$, and hence for all $x$, since both sides are polynomials.

For the second identity, we compare the vertical displacements along the two chains of $K_i$ (keeping the two lists of gaps separate).  Let $a_j \geq 0$ be the horizontal length of the edge of slope $s_j$ on the lower chain (with $a_j = 0$ if there is no such edge).  Since $s_j = s_L - \sum_{j < k \leq L} g_k$, the displacement along this chain is
\begin{equation}\label{lower-disp}
 \sum_{j=0}^L a_j s_j = s_L w_i - \sum_{k=1}^L g_k \sum_{j < k} a_j = s_L w_i - \sum_{k=1}^L g_k z_{k,i},
\end{equation}
where $z_{k,i}$ is the $i^{\mathrm{th}}$ component of $z_k$.  Similarly, the displacement along the upper chain is $t_M w_i + \sum_{k=1}^M g'_k z'_{k,i}$.  The two chains have the same endpoints, so these displacements are equal, and we obtain the second identity with $c := s_L - t_M$.

Now we prove (ii).  We run the above construction in reverse (again keeping the two lists separate), taking the last lower slope to be $c$ and the last upper slope to be $0$.  Set $s_j := c - \sum_{j < k \leq L} g_k$ and $t_j := \sum_{j < k \leq M} g'_k$, with the conventions $z_0 = z'_0 := 0$ and $z_{L+1} = z'_{M+1} := w$.  For each $i$, let $\varphi_i$ be the piecewise linear function on $[0,w_i]$ with $\varphi_i(0)=0$ whose graph consists of the successive edges $(z_{j+1,i} - z_{j,i})(1,s_j)$ for $0 \leq j \leq L$, and define $\psi_i$ similarly using the edges $(z'_{j+1,i}-z'_{j,i})(1,t_j)$ for $0 \leq j \leq M$.  (The horizontal lengths of these edges are non-negative by \eqref{order}.)  Since the $s_j$ are increasing and the $t_j$ are decreasing, $\varphi_i$ is convex and $\psi_i$ is concave.  By \eqref{lower-disp} and its analogue for the upper chain, and by the hypothesis, we have $\varphi_i(w_i) = \psi_i(w_i)$ and $\varphi_i \leq \psi_i$.  Let $K_i$ be the region between the two graphs, which is a polygon (possibly a segment or a point) with lower chain $\varphi_i$ and upper chain $\psi_i$.  These polygons have at most $(L+1)+(M+1) = N+2$ oriented edge directions in total, and their functions $p,q$ are given by $p = z_k$ on $[s_{k-1},s_k)$ and $w - q = z'_k$ on $[t_k,t_{k-1})$.  The first identity now follows as in (i).
\end{proof}

\keepspace{5\baselineskip}
We now have the tools we need to prove the main theorem.

\begin{proof}[Proof of Theorem \ref{thm:gram}]  We begin by reducing the number of gaps.  We claim that if $B$ is realised by polygons $K_1,\dots,K_n$, then there is a gap datum of length $1 \leq N \leq \binom{r+2}{2}-2$ such that
\begin{equation}\label{gap-B}
 2 x^T B x = \sum_{k=1}^N g_k\, (x \cdot z_k)\, (x \cdot (w - z_k)) \quad \text{and} \quad \sum_{k=1}^N g_k z_k = c w
\end{equation}
for all $x \in \R^n$ and some real $c$.  After a common rotation (which does not affect $B$), we can assume that none of the $K_i$ has a vertical edge.  Proposition~\ref{prop:gaps}(i) then gives a gap datum satisfying \eqref{gap-B}, but its length $N'$ could be very large.  Let $U$ be the image of $B$, which has dimension $r$ and is the orthogonal complement of the kernel of $B$.  If $y$ lies in this kernel, then by Lemma~\ref{lem:kernel} the polygons $\sum_{y_i > 0} y_i K_i$ and $\sum_{y_i<0} (-y_i) K_i$ have the same width and the same functions $p,q$, so that $y \cdot w = y \cdot p(u) = y \cdot q(u) = 0$ by \eqref{additive}.  Thus $w$ and all the $z_k$ lie in $U$.

Let $\mathcal{Q}$ be the space of quadratic forms $x^T A x$, where $A$ is a symmetric matrix with image in $U$.  Writing $\overline{z}$ for the image of $z \in U$ in $U/\R w$, we can combine the two identities in \eqref{gap-B} into the single identity
\[ \bigl( 2 x^T B x,\ 0 \bigr) = \sum_{k=1}^{N'} g_k \bigl( (x \cdot z_k)(x \cdot (w - z_k)),\ \overline{z_k} \bigr) \]
in the space $\mathcal{Q} \oplus (U/\R w)$, which has dimension $\binom{r+1}{2} + r - 1 = \binom{r+2}{2} - 2$ (note that $w \neq 0$, since $B \neq 0$).  By Carath\'eodory's theorem for cones \cite[Corollary 17.1.2]{rockafellar}, we can replace the $g_k$ by non-negative reals, at most $\binom{r+2}{2}-2$ of which are non-zero, in such a way that \eqref{gap-B} still holds (for a new value of $c$).  Deleting the pairs $(g_k,z_k)$ with $g_k = 0$ (which merges consecutive edge directions), we obtain the claim.

Now we pass from gap data to ordered Gram factorisations.  Replacing $w, z_k, g_k, c$ by $\lambda w, \lambda z_k, g_k/\lambda^2, c/\lambda^2$ for some $\lambda > 0$, we can assume that $\sum_k g_k = 2$.  We then set
\[ m := w, \qquad h_k := \sqrt{g_k/2}, \qquad v_k := h_k (2 z_k - m), \]
so that $\sum_k h_k^2 = 1$.  Since $(x \cdot z_k)(x \cdot (m - z_k)) = \frac{1}{4} ( (x \cdot m)^2 - (x \cdot (2z_k - m))^2 )$, the first part of \eqref{gap-B} is equivalent to \eqref{gram}.  The second part is equivalent to $\sum_k h_k v_k = \delta m$ with $\delta := c-1$, where $\delta \in [-1,1]$ because $0 \leq \sum_k g_k z_k \leq 2m$.  Finally, since $v_k/h_k = 2z_k - m$, the bounds $0 \leq z_k \leq m$ are equivalent to the bounds in \eqref{bounds}, and the ordering in \eqref{order} is equivalent to (iii).  Thus $B$ has an ordered Gram factorisation with $N$ terms if and only if there is a gap datum of length $N$ satisfying \eqref{gap-B}.

We can now finish the proof.  If $B$ has an ordered Gram factorisation with $N$ terms, then by Proposition~\ref{prop:gaps}(ii) it is realised by polygons with at most $N+2$ oriented edge directions in total.  Conversely, if $B$ is realised by polygons, then by the above claim it has an ordered Gram factorisation with $N \leq \binom{r+2}{2}-2$.  It remains to show that every mixed-area matrix $B \neq 0$ is realised by polygons.  Approximating the sets that realise $B$ by polygons, we obtain a sequence of non-zero matrices $B^{(j)}$ that converge to $B$ and are realised by polygons.  By what we have already proved (and the trivial bound $r \leq n$), each $B^{(j)}$ is realised by polygons with at most $\binom{n+2}{2}$ vertices each, and by Lemma~\ref{lem:normal} we can assume that these polygons all lie in a fixed bounded set.  Passing to a subsequence along which all the vertices converge, we obtain polygons realising $B$, as required.
\end{proof}

We close this section by giving two examples.  The first can be worked out by hand, and the reader may wish to keep it in mind as a model case.

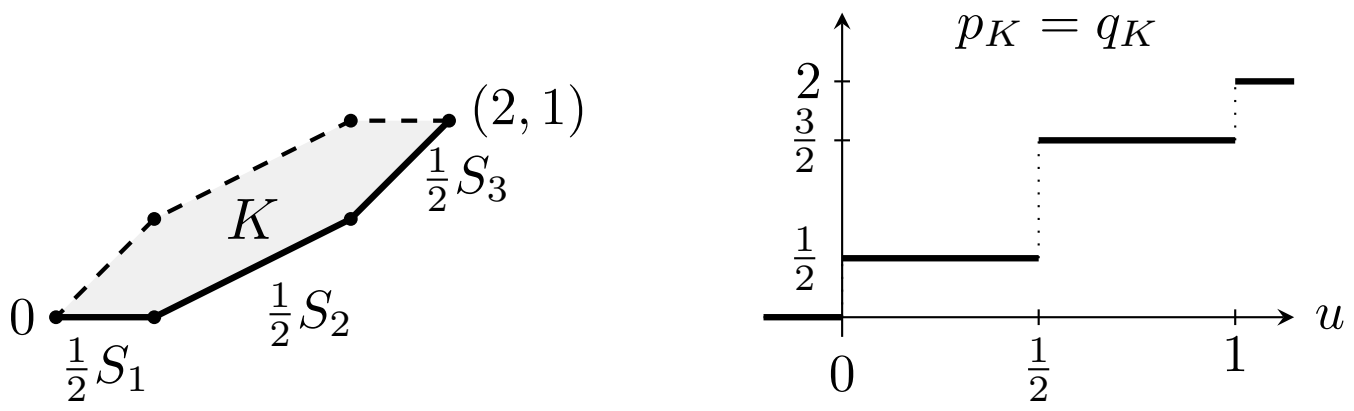
\begin{figure}[H]
\centering
\begin{tikzpicture}[scale=1.3,>=stealth]
\begin{scope}
\fill[gray!12] (0,0)--(0.5,0)--(1.5,0.5)--(2,1)--(1.5,1)--(0.5,0.5)--cycle;
\draw[very thick] (0,0)--(0.5,0)--(1.5,0.5)--(2,1);
\draw[thick,dashed] (2,1)--(1.5,1)--(0.5,0.5)--(0,0);
\foreach \p in {(0,0),(0.5,0),(1.5,0.5),(2,1),(1.5,1),(0.5,0.5)} \fill \p circle (1pt);
\node[below] at (0.25,0) {\small $\frac12 S_1$};
\node[below right] at (0.95,0.28) {\small $\frac12 S_2$};
\node[right] at (1.75,0.7) {\small $\frac12 S_3$};
\node at (1,0.5) {$K$};
\node[left] at (0,0) {\small $0$}; \node[right] at (2,1.05) {\small $(2,1)$};
\end{scope}
\begin{scope}[xshift=4cm]
\draw[->] (-0.4,0)--(2.3,0) node[right] {\small $u$};
\draw[->] (0,-0.1)--(0,1.55);
\draw[very thick] (-0.4,0)--(0,0); \draw[very thick] (0,0.3)--(1,0.3); \draw[very thick] (1,0.9)--(2,0.9); \draw[very thick] (2,1.2)--(2.3,1.2);
\draw[dotted] (0,0)--(0,0.3); \draw[dotted] (1,0.3)--(1,0.9); \draw[dotted] (2,0.9)--(2,1.2);
\node[below] at (0,-0.1) {\small $0$}; \node[below] at (1,0) {\small $\frac12$}; \node[below] at (2,0) {\small $1$};
\draw (1,-0.04)--(1,0.04); \draw (2,-0.04)--(2,0.04);
\node[left] at (0,0.3) {\small $\frac12$}; \node[left] at (0,0.9) {\small $\frac32$}; \node[left] at (0,1.2) {\small $2$};
\draw (-0.04,0.9)--(0.04,0.9); \draw (-0.04,1.2)--(0.04,1.2);
\node at (1.1,1.45) {\small $p_K = q_K$};
\end{scope}
\end{tikzpicture}
\caption{The hexagon $K$ from Example~\ref{ex:hexagon} (left), and the cumulative horizontal length $p_K = q_K$ on either of its chains (right).  The two plateaux at heights $\frac{1}{2}$ and $\frac{3}{2}$ give the last row of $(z_1\ z_2 \mid z_3\ z_4)$.}\label{fig:hexagon}
\end{figure}

\begin{example}[Three segments and a hexagon]\label{ex:hexagon}  Let $S_1, S_2, S_3$ be the segments from the origin to $(1,0)$, $(2,1)$, and $(1,1)$ respectively, and let $K := \frac{1}{2}(S_1 + S_2 + S_3)$, which is a hexagon (see Figure~\ref{fig:hexagon}, and cf.\ \cite[Table 1]{as}).  Any two of the three vectors have determinant $\pm 1$, so any two distinct sets among $S_1,S_2,S_3,K$ have mixed area $\frac{1}{2}$.  Since $|K| = \frac{3}{4}$, the mixed-area matrix $B$ of $S_1,S_2,S_3,K$ has diagonal entries $0,0,0,\frac{3}{4}$, and all of its other entries are $\frac{1}{2}$.  The widths are $m = (1,2,1,2)$.  The slopes $0, \frac{1}{2}, 1$ occur on both chains, so there are two lower gaps and two upper gaps, each of size $\frac{1}{2}$.  These gaps sum to $2$, so we do not need to rescale, and $h_1 = \dots = h_4 = \frac{1}{2}$.  Reading off the horizontal distances travelled along each chain, we obtain
\[ (z_1\ z_2 \mid z_3\ z_4) = \left( \begin{array}{cc|cc} 1 & 1 & 0 & 0 \\ 0 & 2 & 0 & 2 \\ 0 & 0 & 1 & 1 \\ 1/2 & 3/2 & 1/2 & 3/2 \end{array} \right), \qquad 
 2 (v_1\ v_2 \mid v_3\ v_4) = \left( \begin{array}{rr|rr} 1 & 1 & -1 & -1 \\ -2 & 2 & -2 & 2 \\ -1 & -1 & 1 & 1 \\ -1 & 1 & -1 & 1 \end{array} \right),
\]
where the bar separates the lower and upper lists.  It is then easy to check (i)--(iii) (with $\delta = 0$).
\end{example}

The purpose of the second example is to show the significance of property (iii).

\begin{example}[Four sets]\label{ex:four}  As Heine observed \cite[p.~119]{heine} (see also \cite[(3.5)]{shephard}), the quadratic form $F(x) := \sum_{1 \leq i < j \leq 4} x_i x_j$ is Lorentzian, but is not a volume polynomial.  Its matrix $B$ has eigenvalues $\frac{3}{2}, -\frac{1}{2}, -\frac{1}{2}, -\frac{1}{2}$, so $F$ is Lorentzian.  If $F$ were realised by $K_1,\dots,K_4$, then these sets would have zero area and positive mixed areas, so they would be segments $[0,v_i]$ (up to translation).  The determinants $D_{ij} := \det(v_i,v_j)$ would then all be equal to $\pm 1$, which contradicts the Pl\"ucker relation
\[ D_{12} D_{34} - D_{13} D_{24} + D_{14} D_{23} = 0, \]
since a sum of three odd integers cannot vanish.  It is instructive to see how Theorem~\ref{thm:gram} detects this.  One can check that (i) and (ii) hold with $h_1 = \dots = h_4 = \frac{1}{2}$ and
\[ m := \sqrt{2}\, (1,1,1,1), \qquad v_k := \frac{1}{\sqrt{2}} \bigl( (1,1,1,1) - 2e_k \bigr), \qquad \delta := \frac{1}{2}. \]
However, the four vectors $v_k/h_k$ are pairwise incomparable, whereas (iii) requires at least two of them to be comparable.  (By Theorem~\ref{thm:gram}, no other choice of $m, v_k, h_k$ satisfies (i)--(iii) either.)  Thus property (iii) cannot be omitted.
\end{example}

It would be interesting to have a description of $\Vnd{4}{2}$ that only involves the ten entries of $B$ (this was done by Averkov and Soprunov \cite[Theorem 3.2]{as} for the six off-diagonal entries).  In principle, it should be possible to eliminate the variables $m, v_k, h_k$ from Theorem~\ref{thm:gram} \cite{bpr}, but we do not know whether the resulting inequalities will be tractable.

\begin{question}\label{q:four}  Can one describe $\Vnd{4}{2}$ by a short explicit Boolean combination of polynomial inequalities in the ten entries of $B$?
\end{question}

\section{Three sets in space}\label{sec:space}

In this section we will prove the remaining direction of Theorem~\ref{thm:semialg}, namely that $\Vnd{n}{d}$ is not semialgebraic when $n, d \geq 3$.  The main step is the case $n = d = 3$, where we consider the polynomials $F_{u,b}$ from the introduction, which we now recall (in slightly greater generality).

Fix $R > 1$ (in the introduction we took $R = 2$).  Place a $1 \times R$ rectangle in the $xy$-plane and unit squares in the $yz$-plane and the $xz$-plane, with sides parallel to the axes.  As in Section~\ref{sec:prelim}, the volume polynomial of these three sets is
\[ (x+z)(Rx+y)(y+z) = R x^2 (y+z) + y^2 (x+z) + z^2 (Rx+y) + (R+1) xyz. \]
We keep the coefficient of $xyz$ fixed, and consider the perturbations
\begin{equation}\label{Fub}
 F_{u,b} := u x^2 (y+z) + b \bigl( y^2(x+z) + z^2(Rx+y) \bigr) + (R+1) xyz
\end{equation}
for $u, b > 0$ (thus the original polynomial is the case $u = R$, $b = 1$).  We are interested in how much larger than $R$ the parameter $u$ can be, if $F_{u,b}$ is to remain a volume polynomial and $b$ is only permitted to decrease by a small amount $\lambda > 0$.  The answer is given by the following theorem.

\begin{theorem}[Logarithmic gain]\label{thm:log}  Let $R > 1$.  Then the quantity
\[ M(R,\lambda) := \sup \{ u - R : u \geq R, \ b \geq 1 - \lambda, \ F_{u,b} \in \Vnd{3}{3} \} \]
satisfies
\begin{equation}\label{M-bound}
 M(R,\lambda) \asymp_R \lambda^2 \log \frac{1}{\lambda}
\end{equation}
for all sufficiently small $\lambda > 0$.
\end{theorem}

By contrast, the Lorentzian condition allows $u$ to increase by $\lambda$.  One can check using \cite[Theorem 2.25]{bh} that $F_{u,b}$ is Lorentzian if and only if $b \leq 1$ and $u + b \leq R+1$ (the three partial derivatives of $F_{u,b}$ are quadratic forms whose matrices have determinants $u^2(R+1)(1-b)$, $b^2(R+1-u-b)$, and $b^2(R(R+1) - u - bR^2)$).

Informally, the bound \eqref{M-bound} arises as follows.  By the discussion after Lemma~\ref{lem:degree}, any realisation of $F_{u,b}$ consists of three planar sets $A, B, C$ (here and in Section~\ref{sec:undecidable}, the letters $B$ and $C$ denote convex sets, and should not be confused with the mixed-area matrix $B$ of Section~\ref{sec:plane} or the cube $\cube$ of Section~\ref{sec:prelim}).  Of the seven coefficients in \eqref{Fub}, the six with a repeated variable are each the product of the area of one of these sets and the width of another (in the direction perpendicular to the plane of the first).  To decrease $b$ one therefore has to remove some area from the two squares without changing their widths, for instance by cutting off a corner.  Cutting off corners from only one or two of the three rectangles does not change the coefficient of $xyz$ (if $C$ is still a rectangle, then it is a sum of two segments, and so $V_3(A,B,C)$ only depends on the widths of $A$ and $B$).  The key observation is that when all three rectangles are cut in a suitable way, the coefficient of $xyz$ decreases by an amount that can be computed explicitly (Lemma~\ref{lem:loss}), and the logarithm comes from optimising this decrease.

We now set up some notation.  Let $P$ be a polygon in a coordinate plane, and let $W_P$ and $H_P$ be the width and height of its bounding rectangle.  We define the \emph{deficit} of $P$ to be $\Delta(P) := W_P H_P - |P|$.  As in Section~\ref{sec:plane}, we direct the edges of $P$ counterclockwise.  An edge $(u,v)$ is \emph{axial} if $uv = 0$.  The other edges fall into four groups according to the signs $(\sigma,\nu)$ of $(u,v)$ (one group for each corner of the bounding rectangle), and for each group we define
\[ f^P_{\sigma\nu}(r) := \sum_{|v| \geq r|u|} |u| \qquad (r > 0), \]
where the sum is over the edges $(u,v)$ in that group.  These are the functions $p(-r)$, $w - p(r)$, $q(-r)$, $w-q(r)$ from Section~\ref{sec:plane} (in some order, and for almost every $r$), which arise from splitting the two chains of $P$ at slope zero.  A useful feature of these functions is that the deficit is a sum of squares,
\begin{equation}\label{deficit}
 2 \Delta(P) = \sum_{\sigma,\nu} \int_0^\infty f^P_{\sigma\nu}(r)^2\ dr.
\end{equation}
To see this, let $\ell$ be the total length of the vertical edges of $P$, and write $w := W_P$.  Lemma~\ref{lem:area} gives $2|P| = w\ell + \sum_f \int_0^\infty f(w-f)\ dr$, where $f$ ranges over the four functions $f^P_{\sigma\nu}$, while $\sum_f \int_0^\infty f\ dr = 2H_P - \ell$ (the integral of $f^P_{\sigma\nu}$ is the sum of $|v|$ over the corresponding group).

Now let $A$, $B$, $C$ be polygons in the $xy$-plane, the $yz$-plane, and the $xz$-plane respectively.  We write $(\alpha,\beta)$, $(u,v)$, $(s,t)$ for their edges, using the coordinates $(x,y)$, $(y,z)$, $(x,z)$ on the three planes.  Let $D$ be the decrease in the coefficient of $xyz$ (that is to say, in $6V_3(A,B,C)$) when the bounding rectangles of $A, B, C$ are replaced by $A, B, C$ themselves.

\begin{lemma}[Loss of mixed volume]\label{lem:loss}  With the above notation, one has
\begin{equation}\label{loss}
 D = \sum_{(u,v)} \sum_{\tau = \pm 1} |v| \int_0^\infty f^A_{-\nu,\tau}(r)\, f^C_{\sigma,\tau}\bigl( |v/u|\, r \bigr)\ dr,
\end{equation}
where $(u,v)$ ranges over the non-axial edges of $B$, and $\sigma := \sgn u$, $\nu := \sgn v$.  In particular,
\begin{equation}\label{loss-bound}
 D \leq 2 \sqrt{\Delta(A) \Delta(C)}\, \min \bigl\{ \sqrt{W_B H_B},\ L(B) \bigr\}, \qquad L(B) := \sum_{(u,v)} \sqrt{|uv|}.
\end{equation}
\end{lemma}

\begin{figure}[H]
\centering
\begin{tikzpicture}[scale=1.25,>=stealth]
\fill[gray!12] (0.6,0.4)--(4,0.4)--(4,0.8)--(3.4,2)--(2.3,2.75)--(1,3)--(0.6,3)--cycle;
\draw[dashed] (4,0.8)--(4,3)--(1,3);
\draw[very thick] (4,0.8)--(3.4,2)--(2.3,2.75)--(1,3);
\draw (0.6,3)--(1,3); \draw (4,0.4)--(4,0.8);
\foreach \p in {(4,0.8),(3.4,2),(2.3,2.75),(1,3)} \fill \p circle (1.2pt);
\draw[->,thick] (3.4,2)--(4.5,2.9) node[right] {\small $(p,q)$};
\draw[densely dotted,thick] (3.4,2)--(4,2);
\draw[densely dotted,thick] (3.4,2)--(3.4,3);
\node[below] at (3.72,2.0) {\small $h$};
\node[left] at (3.4,2.55) {\small $k$};
\node at (2,1.4) {$A$};
\end{tikzpicture}
\caption{The upper right corner of $A$.  The support lost in the direction $(p,q)$ is $ph + qk$, where $h$ is the horizontal displacement before the supporting vertex and $k$ is the vertical displacement after it.}\label{fig:loss}
\end{figure}
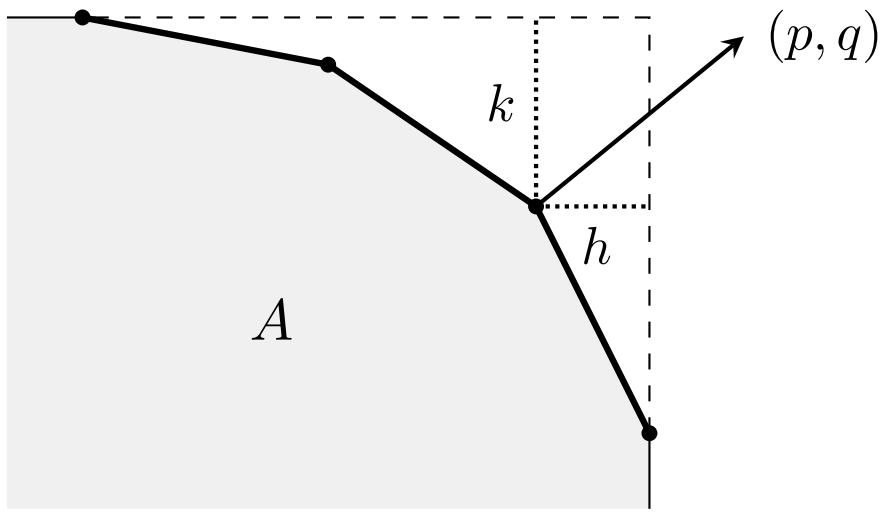

\begin{proof}  Suppose first that $A, B, C$ have positive area and no axial edges.  We will compute the mixed volume $V_3(A,B,C)$ using the facets of $B+C$.  An edge $(0,u,v)$ of $B$ and an edge $(s,0,t)$ of $C$ span a parallelogram with area vector $\pm (ut, vs, -us)$.  This parallelogram is a facet of $B+C$ when one of these two vectors is an outward normal for both edges, which happens when $us > 0$ (the outward area vector then being $\sgn(u) (ut,vs,-us)$).  The other facets of $B+C$ are two translates of $B$ and two translates of $C$.  Recall that $3V_3(A,Q,Q) = \sum_F h_A(n_F)$ for any full-dimensional polytope $Q$, where $F$ ranges over the facets of $Q$ and $n_F$ is the outward area vector of $F$ \cite[\S 5.1]{schneider}.  Applying this with $Q = B+C$ and expanding the left-hand side with multilinearity, we see that the translates of $B$ and $C$ account for the terms $3V_3(A,B,B)$ and $3V_3(A,C,C)$, and thus
\[ 6 V_3(A,B,C) = \sum_{us > 0} h_A\bigl( |u| t, |s| v \bigr), \]
where the sum is over pairs of edges $(u,v)$ of $B$ and $(s,t)$ of $C$.

If we replace $A$ by its bounding rectangle in this formula, the right-hand side becomes $6V_3$ of the three bounding rectangles (the $|s|$ of the edges of $C$ with a given sign of $s$ sum to $W_C$, the $|t|$ of all the edges of $C$ sum to $2H_C$, and similarly for $B$).  Thus $D$ is the sum of the support lost by $A$ in the directions $(|u|t, |s|v)$.  To compute this loss, consider a direction $(p,q)$ with $p, q > 0$.  The support of the bounding rectangle is attained at its upper right corner, and if we follow the edges $(\alpha,\beta)$ of $A$ with $\alpha < 0 < \beta$ from the right side to the top side, then the support of $A$ is attained at the vertex where the slope $\beta/|\alpha|$ drops below $p/q$.  The loss is $p$ times the horizontal displacement before this vertex, plus $q$ times the vertical displacement after it (see Figure~\ref{fig:loss}), which is equal to
\[ \sum_{\alpha < 0 < \beta} \min \{ p|\alpha|, q|\beta| \} = q \int_0^{p/q} f^A_{-,+}(r)\ dr. \]
The other three corners are treated in the same way, and thus we conclude that the pair of edges $(u,v)$, $(s,t)$ contributes
\[ |s|\,|v| \int_0^{|ut/sv|} f^A_{-\nu,\sgn t}(r)\ dr \]
to $D$.  Summing over the edges $(s,t)$ of $C$ with a given sign $\tau$ of $t$ gives \eqref{loss}.  Both sides of \eqref{loss} are continuous in $A, B, C$ (a triple of edges contributes at most $\min\{|\alpha u t|, |\beta v s|\}$ to the right-hand side, which is small when one of the edges is nearly axial), and so \eqref{loss} holds for all polygons by a limiting argument.

Now we prove \eqref{loss-bound}.  Write $a_{\sigma\nu}$ and $c_{\sigma\nu}$ for the $L^2$ norms of $f^A_{\sigma\nu}$ and $f^C_{\sigma\nu}$.  By the Cauchy--Schwarz inequality and a change of variables, \eqref{loss} gives
\[ D \leq \sum_{(u,v)} \sum_{\tau = \pm 1} \sqrt{|uv|}\ a_{-\nu,\tau}\, c_{\sigma,\tau}. \]
Applying the Cauchy--Schwarz inequality in $\tau$ and using \eqref{deficit}, we obtain the bound involving $L(B)$.  If we instead apply it to the whole sum (pairing $\sqrt{|v|}$ with $a$ and $\sqrt{|u|}$ with $c$), and note that the $|v|$ of either sign sum to at most $H_B$ and the $|u|$ of either sign sum to at most $W_B$, we get the other bound.
\end{proof}

The first bound in \eqref{loss-bound} takes no account of the shape of $B$.  The second is useful when $B$ nearly fills its bounding rectangle.  More precisely, if $W_B = H_B = 1$ and $\Delta(B) \leq \eps$ for some $0 < \eps \leq \frac{1}{2}$, then
\begin{equation}\label{LB}
 L(B) = \frac{1}{2} \sum_f \int_0^\infty f(r)\ \frac{dr}{\sqrt{r}} \ll \sqrt{\eps \log \frac{1}{\eps}},
\end{equation}
where $f$ ranges over the four functions $f^B_{\sigma\nu}$.  The identity here follows from the definition of $f$.  For the bound, we have $f(r) \leq \min(1,1/r)$, so the regions $r \leq \eps$ and $r \geq 1/\eps$ contribute $O(\sqrt{\eps})$, and on the remaining region we use the Cauchy--Schwarz inequality and \eqref{deficit}.  Combining \eqref{loss-bound} and \eqref{LB}, we conclude that
\begin{equation}\label{loss-final}
 D \leq 2 \sqrt{\Delta(A) \Delta(C)} \quad \text{and} \quad D \ll \sqrt{\Delta(A) \Delta(C)\, \eps \log \frac{1}{\eps}}
\end{equation}
whenever $W_B = H_B = 1$, where the second bound also requires $\Delta(B) \leq \eps \leq \frac{1}{2}$.  Since $D$ and the deficits are continuous in the Hausdorff metric, \eqref{loss-final} also holds when $A, B, C$ are arbitrary planar convex sets.

\begin{proof}[Proof of Theorem \ref{thm:log}]  We begin with the upper bound.  Let $A, B, C$ be convex sets realising $F_{u,b}$ for some $u \geq R$ and $b \geq 1-\lambda$.  By the discussion after Lemma~\ref{lem:degree}, these sets lie in three planes through the origin (after translation), no two of which are parallel.  We claim that these planes do not have a line in common.  If they did, then the coefficient of $x^2 y$ would be the product of $|A|$, the width of $B$ perpendicular to this line, and the sine of the angle between the planes of $A$ and $B$, and similarly for the other coefficients with a repeated variable.  The product of the coefficients of $x^2y$, $y^2z$, $z^2x$ would then equal the product of the coefficients of $xy^2$, $yz^2$, $zx^2$, whereas the ratio of these products is $R \neq 1$.  After a linear change of variables (which multiplies the volume polynomial by a positive constant), we can thus assume that $A, B, C$ lie in the $xy$-plane, the $yz$-plane, and the $xz$-plane respectively.

Each coefficient with a repeated variable is now an area times a width.  Comparing the coefficients of $x^2y$ and $x^2z$, of $y^2x$ and $y^2z$, and of $z^2x$ and $z^2y$, we see that
\[ w_z(B) = w_z(C), \qquad w_x(A) = w_x(C), \qquad w_y(A) = R\, w_y(B), \]
where $w_x, w_y, w_z$ denote the widths along the three axes.  Rescaling the axes, we can assume that the bounding rectangles of $A, B, C$ have dimensions $1 \times R$, $1 \times 1$, and $1 \times 1$ respectively.  The volume polynomial of $A,B,C$ is then $T F_{u,b}$ for some $T > 0$, so that
\[ |A| = uT, \qquad |B| = |C| = bT, \qquad 6V_3(A,B,C) = (R+1) T. \]
Since $|A| \leq R \leq u$, the quantity $\ell := 1 - T$ is non-negative, and we have
\[ D = (R+1)\ell, \qquad \Delta(A) = R\ell - (u-R)T, \qquad \Delta(B) = \Delta(C) = 1 - bT \leq \ell + \lambda. \]
From the first bound in \eqref{loss-final} we have $(R+1)^2 \ell^2 \leq 4 R \ell (\ell + \lambda)$, and hence $(R-1)^2 \ell \leq 4R\lambda$.  In particular $T \geq \frac{1}{2}$ and $\Delta(B), \Delta(C) \ll_R \lambda$ when $\lambda$ is small enough.  The second bound in \eqref{loss-final} (with $\eps$ comparable to $\lambda$) then gives
\[ (u-R) T = \frac{R}{R+1} D - \Delta(A) \leq O_R\Bigl( \lambda \sqrt{\log \tfrac{1}{\lambda}} \Bigr) \sqrt{\Delta(A)} - \Delta(A) \ll_R \lambda^2 \log \frac{1}{\lambda}, \]
where the last step follows by completing the square in $\sqrt{\Delta(A)}$.  This is the upper bound in \eqref{M-bound}.

Now we turn to the lower bound.  We cut off the lower right corner of each of the unit squares $B$ and $C$, and the upper right corner of the $1 \times R$ rectangle $A$.  Writing $f := f^A_{-,+}$, we see from \eqref{deficit} and \eqref{loss} that
\[ \frac{R}{R+1} D - \Delta(A) = \int_0^\infty \Bigl( fg - \frac{1}{2} f^2 \Bigr)\ dr, \qquad g(r) := \frac{R}{R+1} \sum_{(u,v)} v\, f^C_{+,+}\Bigl( \frac{v}{u} r \Bigr), \]
where $(u,v)$ ranges over the edges of the cut in $B$.  For given $B$ and $C$, the best choice of $f$ is therefore $g$ itself (provided that the corresponding cut fits inside the rectangle).  Now an edge of slope $\kappa$ in $B$ and an edge of slope $\kappa'$ in $C$ contribute a jump to $g$ at $\kappa'/\kappa$.  If we use the same $N$ slopes in geometric progression for both cuts, then the $N^2$ pairs of edges only produce $2N-1$ distinct jumps, which will make $\int g^2$ large.  We therefore use the edges
\begin{equation}\label{edges}
 a(2^{-j}, 2^j) \quad (1 \leq j \leq N), \qquad N := \Bigl\lfloor \log_4 \frac{1}{\lambda} \Bigr\rfloor, \qquad a^2 := \frac{\lambda}{2N}
\end{equation}
for each of the two cuts.  The horizontal and vertical components of these edges sum to at most $a 2^{N+1} \leq \sqrt{2/N}$, so the cuts fit inside the unit squares, and from \eqref{deficit} we have
\[ 2\Delta(B) = 2\Delta(C) = a^2 \sum_{i,j=1}^N 2^{-|i-j|} \leq 3 N a^2, \]
so that $\Delta(B) = \Delta(C) \leq \lambda$.  Reading off the jumps of $g$, we see that $f = g$ when the cut in $A$ has the edges
\[ \frac{R}{R+1} a^2 \bigl( -2^{i-j}, 2^{j-i} \bigr) \quad (1 \leq i,j \leq N) \]
(sorted by slope and with parallel edges merged).  The components of these edges sum to at most $2a^2 2^N \leq 1$, so this cut will fit inside the rectangle.  With this choice we have $\frac{R}{R+1} D = 2\Delta(A)$.  For each $|k| < N$, the $N - |k|$ edges with $j - i = k$ are parallel, and thus their horizontal components are added together before squaring in \eqref{deficit}.  Discarding the cross terms between distinct directions, we conclude that
\[ 2 \Delta(A) \geq \Bigl( \frac{R}{R+1} \Bigr)^2 a^4 \sum_{|k| < N} (N - |k|)^2 \geq \frac{1}{6} a^4 N^3 \gg \lambda^2 \log \frac{1}{\lambda}. \]
The volume polynomial of $A, B, C$ is $T F_{u,b}$, where $T := 1 - D/(R+1)$, $u := |A|/T$, and $b := |B|/T$.  We have $0 < T \leq 1$ (since $D \leq 2 \sqrt{R\lambda}$ by \eqref{loss-final}), $b \geq 1 - \Delta(B) \geq 1 - \lambda$, and
\[ (u - R) T = \frac{R}{R+1} D - \Delta(A) = \Delta(A). \]
Since $F_{u,b}$ lies in $\Vnd{3}{3}$ (as $\Vnd{3}{3}$ is a cone), this gives the lower bound in \eqref{M-bound}.
\end{proof}

To pass from cubics to higher degrees, we multiply by a power of $x$.  We saw in Section~\ref{sec:prelim} that $x^k F$ is a volume polynomial whenever $F$ is.  The converse is true when $F$ has degree at most one in $x$ \cite[Proposition 2.6]{menges}, but each variable occurs quadratically in \eqref{Fub}.  The following lemma is a substitute for the converse in this case.

\begin{lemma}[Multiplying by a power of $x$]\label{lem:power}  Let $F = G + xH + x^2 J$ be a homogeneous polynomial of degree $d$ in $n$ variables, where $G, H, J$ do not depend on the variable $x$.  Let $k \geq 1$, and set $\gamma := \frac{2(k+1)}{k+2}$.
\begin{enumerate}[label=\textup{(\roman*)}]
\item If $F \in \Vnd{n}{d}$, then $x^k (G + xH + \gamma x^2 J) \in \Vnd{n}{d+k}$.
\item If $x^k (G + xH + \gamma x^2 J) \in \Vnd{n}{d+k}$, then $G + xH + \tau x^2 J \in \Vnd{n}{d}$ for some $\tau \geq 1$.
\end{enumerate}
In particular, if $J = 0$, then $F \in \Vnd{n}{d}$ if and only if $x^k F \in \Vnd{n}{d+k}$.
\end{lemma}

\begin{proof}  We begin with (i).  Let $A$ be the set corresponding to $x$ in a realisation of $F$ in $\R^d$, and let $L$ be the sum of the other sets (weighted by their variables), so that $|sA + L| = G + sH + s^2 J$.  Let $\Sigma \subset \R^k$ be the standard simplex, and let $\rho(v) := (k+1)(1 - v_1 - \dots - v_k)$.  In $\R^d \times \R^k$, we replace $A$ by the set $\{ (a,v) : v \in \Sigma, a \in \rho(v) A \}$ (which is convex, as $\rho$ is affine), and leave the other sets in $\R^d \times \{0\}$.  Slicing over $x\Sigma$, we see that the volume of the resulting sum is
\[ x^k \int_\Sigma \bigl( G + x \rho(v) H + x^2 \rho(v)^2 J \bigr)\ dv. \]
On $\Sigma$, the function $\rho$ has mean $1$ and mean square $\gamma$, so this is $\frac{1}{k!} x^k (G + xH + \gamma x^2 J)$, and (i) follows.

Now we prove (ii).  We can assume that the polynomial in (ii) is non-zero, and is equal to $|xK + L|$ for some convex sets $K, L$ in $\R^{d+k}$ containing the origin, where $L$ is the sum of the sets other than $K$ (weighted by their variables).  By Lemma~\ref{lem:degree}, $L$ lies in a subspace $W$ of dimension $d$, and the span $U$ of $K$ has dimension at most $k+2$.  Since $U + W = \R^{d+k}$, the space $P := U \cap W$ has dimension at most two.  After applying a shear that fixes $W$, we can assume that $U = P \oplus W^\perp$.  Let $Z$ be the projection of $K$ to $W^\perp$, and for $v \in Z$ let $A_v := \{ p \in P : p + v \in K \}$.  Slicing over $xZ$, we obtain
\[ |xK + L| = x^k |Z|\ \E\, |x A_v + L|_W, \]
where the expectation is over $v$ drawn uniformly from $Z$.  Let $A \subset P$ be the Minkowski average of the $A_v$, that is to say the convex set with support function $h_A = \E h_{A_v}$ (cf.\ \cite[Proposition 2.7]{mm}).  The term in $|xA_v + L|_W$ that is linear in $x$ is a mixed volume which depends linearly on $h_{A_v}$ \cite[\S 5.1]{schneider}, and so its expectation is the corresponding term for $A$.  If $\dim P \leq 1$, there are no higher terms, and we conclude that $J = 0$ and $|Z|\, |xA+L|_W = G + xH$.

Now suppose that $\dim P = 2$, and write $a := \E |A_v|$ and $b := |A|$ (which are positive, as $K$ has non-empty interior in $U$).  The coefficient of $x^2$ in $|xA_v + L|_W$ is $|A_v|$ times the volume of the projection of $L$ along $P$, and similarly for $A$.  Thus
\[ |Z|\, |xA + L|_W = G + xH + \gamma \frac{b}{a} x^2 J. \]
To compare $a$ and $b$, we slice the set $K + sA$ in the same way to obtain
\[ |K + sA|_U = |Z|\ \E\, |A_v + sA| = |Z| \bigl( a + 2bs + bs^2 \bigr). \]
As $U$ has dimension $k+2$, Theorem~\ref{thm:shephard} gives $\bigl( \frac{2b}{k+2} \bigr)^2 \geq ab / \binom{k+2}{2}$, or in other words $\gamma b/a \geq 1$.  In both cases, (ii) follows after a dilation by $|Z|^{1/d}$.
\end{proof}

Finally, we need the following simple fact, which makes precise the assertion in the introduction that semialgebraic functions of one variable cannot exhibit logarithmic behaviour.

\begin{lemma}[No logarithms]\label{lem:nolog}  Let $g \colon (0,\eps) \to \R$ be a function such that $g(\lambda) \asymp \log \frac{1}{\lambda}$ as $\lambda \to 0$.  Then $g$ is not semialgebraic.
\end{lemma}

\begin{proof}  Suppose that the graph of $g$ is semialgebraic.  Then it is a finite union of sets, each of which is defined by finitely many polynomial equations and strict polynomial inequalities.  Each of these sets must involve a non-trivial equation (otherwise it would be open, and the graph of a function contains no open set), and on multiplying these equations together we obtain a non-zero polynomial $Q(\lambda,t) = \sum_{j,k} c_{j,k} \lambda^j t^k$ with $Q(\lambda, g(\lambda)) = 0$ for all $0 < \lambda < \eps$.  Let $j_0$ be the least $j$ for which some $c_{j,k}$ is non-zero, and let $k_0$ be the largest $k$ for which $c_{j_0,k}$ is non-zero.  As $\lambda \to 0$, the term $c_{j_0,k_0} \lambda^{j_0} g(\lambda)^{k_0}$ has magnitude comparable to $\lambda^{j_0} \log^{k_0} \frac{1}{\lambda}$, and dominates all the other terms of $Q(\lambda,g(\lambda))$, a contradiction.
\end{proof}

\keepspace{5\baselineskip}
We are now ready to finish the proof of Theorem~\ref{thm:semialg}.

\begin{proof}[Proof of Theorem \ref{thm:semialg}]  The ``if'' direction was proved in Section~\ref{sec:plane}.  For the converse, suppose that $\Vnd{n}{d}$ is semialgebraic for some $n, d \geq 3$.  By Section~\ref{sec:prelim}, $\Vnd{3}{d}$ consists of the polynomials in $\Vnd{n}{d}$ that only depend on three of the variables, and so $\Vnd{3}{d}$ is semialgebraic also.

Take $R = 2$ and $k := d - 3$.  For $k \geq 1$, let $M_k(\lambda)$ be defined as in Theorem~\ref{thm:log}, but with the condition $F_{u,b} \in \Vnd{3}{3}$ replaced by $x^k F_{\gamma u, b} \in \Vnd{3}{d}$, and set $M_0 := M(2,\cdot)$.  We claim that $M_k = M_0$.  If $F_{u,b} \in \Vnd{3}{3}$, then $x^k F_{\gamma u,b} \in \Vnd{3}{d}$ by Lemma~\ref{lem:power}(i), so $M_k \geq M_0$.  Conversely, if $x^k F_{\gamma u,b} \in \Vnd{3}{d}$, then Lemma~\ref{lem:power}(ii) gives $F_{\tau u, b} \in \Vnd{3}{3}$ for some $\tau \geq 1$, and so $u - 2 \leq \tau u - 2 \leq M_0$.

Since $\Vnd{3}{d}$ is semialgebraic, the Tarski--Seidenberg theorem shows that the function $M_k$ is semialgebraic, and hence so is $g(\lambda) := M_k(\lambda)/\lambda^2$.  But $g(\lambda) \asymp \log \frac{1}{\lambda}$ by Theorem~\ref{thm:log}, which contradicts Lemma~\ref{lem:nolog}.
\end{proof}

\section{The general case}\label{sec:general}

In this section we prove Theorem~\ref{thm:general}, and thus find a complete system of inequalities between the mixed volumes of $n$ convex sets in $\R^d$, for every $n$ and $d$.  Throughout, $n, d \geq 2$ are fixed, and $k := \binom{n+d-1}{d}$ is the number of coefficients of a homogeneous polynomial of degree $d$ in $n$ variables.  Let
\[ \mathcal{S} := \{ c \in \R^k_{\geq 0} : S(c) = 1 \} \]
be the simplex of non-negative coefficient vectors of sum one, so that $\Cnd{n}{d} = \Vnd{n}{d} \cap \mathcal{S}$.  Since $\Vnd{n}{d}$ consists of the non-negative multiples of the elements of $\Cnd{n}{d}$, our task is to describe $\Cnd{n}{d}$ inside $\mathcal{S}$.  We write $\dist_1(c, \Cnd{n}{d})$ for the distance from $c$ to $\Cnd{n}{d}$ in the $\ell^1$ norm.

We begin with a brief outline of the argument, which has two steps.  In the first step, we take a (suitably normalised) realisation of a polynomial $F \in \Cnd{n}{d}$, and enclose each of its sets in a polytope whose vertices lie on a fine grid.  By the monotonicity of mixed volumes, the volume polynomial $G$ of these polytopes dominates $F$ coefficientwise, while $G(\one)$ is only slightly larger than $F(\one) = 1$.  As there are only finitely many grid polytopes, this places $\Cnd{n}{d}$ inside a union $U_s$ of finitely many explicit polytopes in $\mathcal{S}$, each of which stays close to $\Cnd{n}{d}$ (Proposition~\ref{prop:grid}).  This union is not convex in general, and thus cannot be described by linear inequalities in $c$.  However, in the second step we show that it can be described (up to acceptable errors) by linear inequalities in the rank one matrix $cc^T$, or equivalently by quadratic inequalities in $c$ (Lemma~\ref{lem:lift}).

Recall from Section~\ref{sec:prelim} that $\cube = [-1,1]^d$, and that $W(K)$ denotes the sum of the coordinate widths of a convex set $K$.  Let $s \geq 1$ be an integer.  We define an \emph{$s$-grid polytope} to be a polytope of the form $r \conv(E)$, where $E$ is a subset of the grid $\cube \cap s^{-1} \Z^d$ that contains the origin, and $r$ is a multiple of $\frac{1}{2n}$ with $0 \leq r \leq 2d^2$.  There are only finitely many such polytopes, and they all have rational vertices.  Let $\mathcal{G}_s$ be the set of volume polynomials $G$ of $n$-tuples of $s$-grid polytopes for which
\[ G(\one) \leq \gamma_s^d, \qquad \text{where } \gamma_s := 1 + \frac{8d^2}{s}. \]
The coefficients of each $G \in \mathcal{G}_s$ are rational (they are mixed volumes of polytopes with rational vertices).  For each such $G$, the set
\[ \Pi_G := \{ c \in \mathcal{S} : c \leq G \text{ coefficientwise} \} \]
is a polytope, and we define $U_s := \bigcup_{G \in \mathcal{G}_s} \Pi_G$.

\begin{proposition}[Comparison with grid polytopes]\label{prop:grid}  For every $s \geq 1$,
\[ \Cnd{n}{d} \subseteq U_s \subseteq \Bigl\{ c \in \mathcal{S} : \dist_1(c, \Cnd{n}{d}) \leq \frac{16 d^3}{s} \Bigr\}. \]
\end{proposition}

\begin{figure}[t]
\centering
\begin{tikzpicture}[scale=1.35]
\fill[gray!18] (-1.0,-1.0) rectangle (-0.5,-0.5);
\fill[gray!18] (-1.0,-0.5) rectangle (-0.5,0.0);
\fill[gray!18] (-1.0,0.0) rectangle (-0.5,0.5);
\fill[gray!18] (-0.5,-1.0) rectangle (0.0,-0.5);
\fill[gray!18] (-0.5,-0.5) rectangle (0.0,0.0);
\fill[gray!18] (-0.5,0.0) rectangle (0.0,0.5);
\fill[gray!18] (-0.5,0.5) rectangle (0.0,1.0);
\fill[gray!18] (0.0,-1.0) rectangle (0.5,-0.5);
\fill[gray!18] (0.0,-0.5) rectangle (0.5,0.0);
\fill[gray!18] (0.0,0.0) rectangle (0.5,0.5);
\fill[gray!18] (0.0,0.5) rectangle (0.5,1.0);
\fill[gray!18] (0.5,-0.5) rectangle (1.0,0.0);
\fill[gray!18] (0.5,0.0) rectangle (1.0,0.5);
\fill[gray!18] (0.5,0.5) rectangle (1.0,1.0);
\fill[gray!18] (1.0,-0.5) rectangle (1.5,0.0);
\fill[gray!18] (1.0,0.0) rectangle (1.5,0.5);
\fill[gray!18] (1.0,0.5) rectangle (1.5,1.0);
\draw[gray!55,very thin,step=0.5] (-2,-2) grid (2,2);
\draw[thick] (-2,-2) rectangle (2,2);
\draw[very thick] (-1.0,-1.0)--(0.5,-1.0)--(1.5,-0.5)--(1.5,1.0)--(-0.5,1.0)--(-1.0,0.5)--cycle;
\draw[thick,fill=gray!45,rotate around={28:(0.25,0.1)}] (0.25,0.1) ellipse (1.3 and 0.62);
\fill (0,0) circle (1.3pt) node[below left=-1pt] {\small $0$};
\node at (0.55,0.3) {$K_i$};
\node at (-1.25,0.82) {$P_i$};
\node[right] at (2,1.6) {$r_i C$};
\draw[<->] (-2,-2.2)--(-1.5,-2.2); \node[below] at (-1.75,-2.2) {\small $r_i/s$};
\end{tikzpicture}
\caption{A convex set $K_i$ containing the origin, and the $s$-grid polytope $P_i$ obtained as the convex hull of the grid cubes that meet $K_i$ (here $d = 2$ and $s = 4$, and $K_i$ is drawn larger than it should be).}\label{fig:grid}
\end{figure}
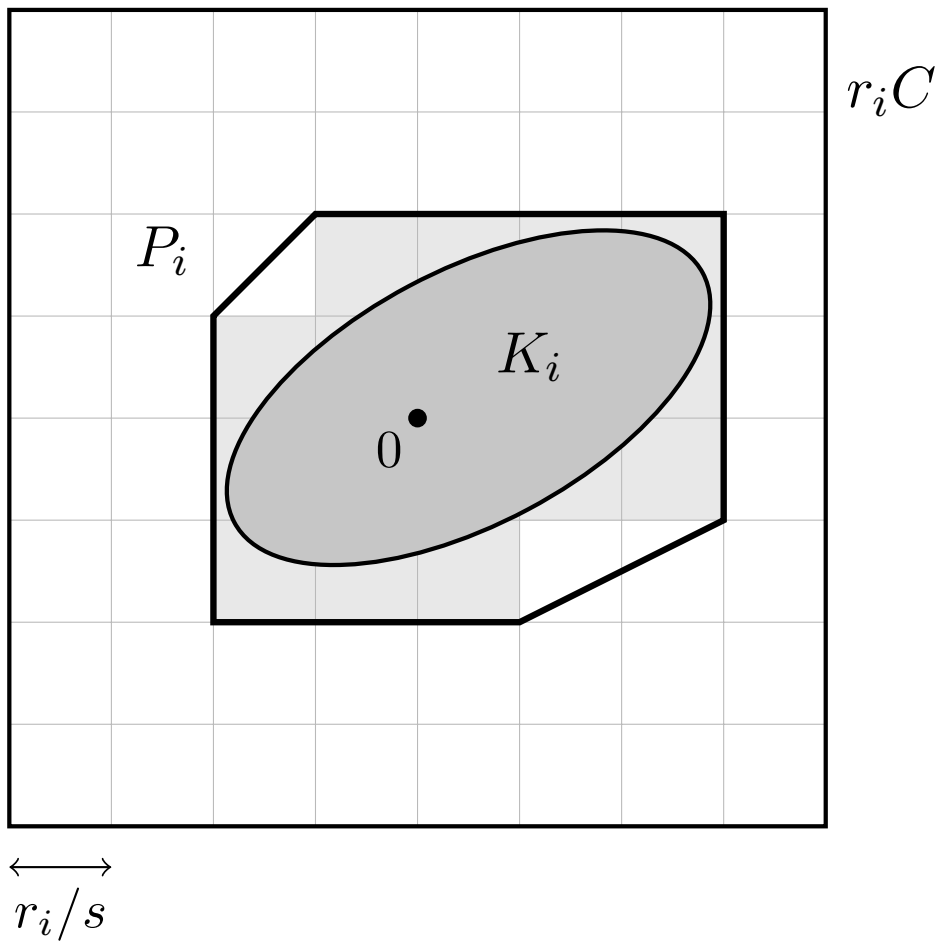

\begin{proof}  We begin with the first inclusion.  Let $F \in \Cnd{n}{d}$, and let $K_1,\dots,K_n$ be a realisation of $F$, so that the sum $K := K_1 + \dots + K_n$ has volume $F(\one) = 1$.  By Lemma~\ref{lem:normal}, we can assume that \eqref{normal} holds, that is to say $0 \in K_i$ for all $i$ and $W(K) \cube \subseteq 4d^2 K$.  Taking volumes in this inclusion gives $W(K) \leq 2d^2$.  On the other hand, since $0 \in K$ we have $K \subseteq W(K) \cube$, and thus $W(K) \geq \frac{1}{2}$.

For each $i$, let $r_i$ be the quantity $W(K_i)$ rounded up to the nearest multiple of $\frac{1}{2n}$.  Then $r_i \leq 2d^2$ (as $W(K_i) \leq W(K)$), and $K_i \subseteq W(K_i) \cube \subseteq r_i \cube$.  We divide the cube $r_i \cube$ into $(2s)^d$ closed cubes of side length $r_i/s$, and let $P_i$ be the convex hull of those cubes that meet $K_i$ (see Figure~\ref{fig:grid}; if $r_i = 0$, we take $P_i := \{0\}$).  Then $P_i$ is an $s$-grid polytope (it contains the origin, since $K_i$ does), and
\[ K_i \subseteq P_i \subseteq K_i + \frac{r_i}{s} \cube. \]
Since $W$ is additive, $r_1 + \dots + r_n \leq W(K) + \frac{1}{2} \leq 2W(K)$.  Summing the above inclusions and using \eqref{normal} gives
\[ K \subseteq P_1 + \dots + P_n \subseteq K + \frac{2W(K)}{s} \cube \subseteq \gamma_s K. \]
Now let $G$ be the volume polynomial of $P_1,\dots,P_n$.  From the second inclusion we have $G(\one) = |P_1 + \dots + P_n| \leq \gamma_s^d$, and thus $G \in \mathcal{G}_s$.  Since $K_i \subseteq P_i$ for all $i$, the monotonicity of mixed volumes shows that $G$ dominates $F$ coefficientwise.  Hence $F \in \Pi_G \subseteq U_s$.

Now we will prove the second inclusion.  Let $c \in \Pi_G$ for some $G \in \mathcal{G}_s$.  Then $G(\one) \geq S(c) = 1$, and the polynomial $G/G(\one)$ lies in $\Cnd{n}{d}$.  Both $c$ and $G/G(\one)$ dominate $c/G(\one)$ coefficientwise, and in both cases the difference has coefficients summing to $1 - 1/G(\one)$.  By the triangle inequality, we see that
\[ \Bigl\| c - \frac{G}{G(\one)} \Bigr\|_1 \leq 2 \Bigl( 1 - \frac{1}{G(\one)} \Bigr) \leq 2 (1 - \gamma_s^{-d}) \leq 2d(\gamma_s - 1) = \frac{16 d^3}{s}, \]
which proves the claim.
\end{proof}

Proposition~\ref{prop:grid} already determines $\Cnd{n}{d}$, as the intersection of the sets $U_s$.  However, $U_s$ is not convex in general.  As an example, the polynomials $x_1^d$ and $x_2^d$ lie in $\Cnd{n}{d}$, but their midpoint does not (by Theorem~\ref{thm:shephard}), and thus this midpoint lies outside of $U_s$ when $s$ is large.  To convert $U_s$ into a system of inequalities, we will use the following lemma (see \cite[\S 3.3]{bd} for a related construction).

\begin{lemma}[Lifting to matrices]\label{lem:lift}  Let $\mathcal{T}$ be a finite collection of polytopes in $\mathcal{S}$, and let $\delta > 0$ be such that any two points in the same polytope $T \in \mathcal{T}$ differ by at most $\delta$ in each coordinate.  Let $D$ be the convex hull of the $k \times k$ matrices $vw^T$, where $v, w$ range over pairs of vertices of the same polytope $T \in \mathcal{T}$.  Then for any $c \in \mathcal{S}$ the following hold.
\begin{enumerate}[label=\textup{(\roman*)}]
\item If $c$ lies in one of the polytopes $T \in \mathcal{T}$, then $cc^T \in D$.
\item If $cc^T \in D$, then $\| c - v \|_1 \leq k \delta$ for some vertex $v$ of one of the polytopes $T \in \mathcal{T}$.
\end{enumerate}
\end{lemma}

Informally, part (ii) says that the matrix $cc^T$ can only be an average of the matrices $vw^T$ if most of the vectors $v, w$ involved are close to $c$.

\begin{proof}  For (i), write $c$ as a convex combination $\sum_a \lambda_a v_a$ of the vertices of $T$.  Then $cc^T = \sum_{a,b} \lambda_a \lambda_b v_a v_b^T$ is a convex combination of the matrices $v_a v_b^T$, and thus lies in $D$.

Now we prove (ii).  By hypothesis, we can write
\[ cc^T = \sum_a \lambda_a v_a w_a^T \]
for some finite convex combination, where for each $a$ the vectors $v_a, w_a$ are vertices of the same polytope in $\mathcal{T}$.  The vectors $c, v_a, w_a$ all lie in $\mathcal{S}$, and thus their coefficients sum to one.  Multiplying the above identity by the vector $\one$ on the right or on the left, and taking traces, we thus obtain
\[ c = \sum_a \lambda_a v_a, \qquad c = \sum_a \lambda_a w_a, \qquad \|c\|_2^2 = \sum_a \lambda_a\, v_a \cdot w_a. \]
From these three identities we can see that
\[ \sum_a \lambda_a \bigl( \|v_a - c\|_2^2 + \|w_a - c\|_2^2 \bigr) = \sum_a \lambda_a \|v_a - w_a\|_2^2 \leq k \delta^2. \]
In particular, there is an $a$ with $\|v_a - c\|_2^2 \leq k\delta^2$, and thus $\|v_a - c\|_1 \leq \sqrt{k}\, \|v_a - c\|_2 \leq k\delta$.
\end{proof}

This lemma can be applied as follows.  For each $G \in \mathcal{G}_s$, cut the polytope $\Pi_G$ along the hyperplanes on which one of the coordinates is a multiple of $\frac{1}{ks}$.  This divides $\Pi_G$ into finitely many polytopes with rational vertices, in each of which any two points differ by at most $\frac{1}{ks}$ in each coordinate.  Let $\mathcal{T}_s$ be the collection of all the polytopes obtained in this way (for all $G \in \mathcal{G}_s$), so that the union of $\mathcal{T}_s$ is $U_s$, and let $D_s$ be the polytope of matrices associated to $\mathcal{T}_s$ by Lemma~\ref{lem:lift}.  Combining Proposition~\ref{prop:grid} with Lemma~\ref{lem:lift} (with $\delta = \frac{1}{ks}$), we obtain the inclusions
\begin{equation}\label{sandwich}
 \Cnd{n}{d} \subseteq \bigl\{ c \in \mathcal{S} : cc^T \in D_s \bigr\} \subseteq \Bigl\{ c \in \mathcal{S} : \dist_1(c, \Cnd{n}{d}) \leq \frac{16 d^3 + 1}{s} \Bigr\}
\end{equation}
for every $s \geq 1$.  We are now ready to prove the theorem.

\begin{proof}[Proof of Theorem \ref{thm:general}]  Let $s \geq 1$.  The polytope $D_s$ has rational vertices, and thus it is the set of solutions of a finite system of linear inequalities with rational coefficients, which can be computed from the vertices.  Each of these inequalities has the form $\sum_{\alpha,\beta} L_{\alpha\beta} M_{\alpha\beta} \geq \kappa$ for a matrix $M = (M_{\alpha\beta})$.  Substituting $M = cc^T$ with $c \in \mathcal{S}$ (so that $S(c) = 1$), this becomes $Q(c) \geq 0$, where $Q$ is the quadratic form
\[ Q(c) := \sum_{\alpha,\beta} L_{\alpha\beta}\, c_\alpha c_\beta - \kappa\, S(c)^2. \]
Thus, for $c \in \mathcal{S}$, one has $cc^T \in D_s$ if and only if $Q(c) \geq 0$ for all the quadratic forms $Q$ obtained in this way.  Now let $Q_1, Q_2, \dots$ be the sequence obtained by listing the quadratic forms arising from $D_1$, then those arising from $D_2$, and so on, and let $N_s$ be the number of forms arising from $D_1,\dots,D_s$.  This sequence can be constructed effectively, since the grid polytopes, the set $\mathcal{G}_s$ (whose elements are computed from mixed volumes of rational polytopes), the vertices of the polytopes in $\mathcal{T}_s$, and the inequalities defining $D_s$ can all be computed.

Part (ii) of the theorem is immediate from the second inclusion in \eqref{sandwich}, with $C_d := 16d^3 + 1$.  Thus we focus on part (i).  Let $c \in \R^k_{\geq 0}$.  We can assume that $c$ is non-zero, since the zero polynomial lies in $\Vnd{n}{d}$ and all the $Q_j$ vanish there.  As the $Q_j$ are homogeneous and $\Vnd{n}{d}$ is a cone, we can then normalise $S(c) = 1$, so that $c \in \mathcal{S}$.  If $c \in \Vnd{n}{d}$, then $c \in \Cnd{n}{d}$, and the first inclusion in \eqref{sandwich} gives $Q_j(c) \geq 0$ for all $j$.  Conversely, if $Q_j(c) \geq 0$ for all $j$, then by \eqref{sandwich} the distance from $c$ to $\Cnd{n}{d}$ is at most $C_d/s$ for every $s$, and thus $c \in \Cnd{n}{d}$ because $\Cnd{n}{d}$ is closed.
\end{proof}

Together with Theorem~\ref{thm:shephard} and Theorem~\ref{thm:semialg}, this also completes the proof of Theorem~\ref{thm:full}, part (ii) having been established in Section~\ref{sec:plane}.

We conclude this section with two remarks.  First, if a polynomial $F$ with non-negative rational coefficients is \emph{not} a volume polynomial, then we can verify this by computing $Q_1(c), Q_2(c), \dots$ until we find a negative value.  We will see in the following section that there is no corresponding procedure to certify that $F$ is a volume polynomial in general.  Second, the number $N_s$ of inequalities produced by the above argument is extremely large, and we have not made a serious attempt to reduce it.  It would be interesting to find a more efficient system of inequalities.

\section{Undecidability}\label{sec:undecidable}

We end this paper with a section of a different flavour from the rest.  We show here that membership in $\Vnd{n}{d}$ is undecidable in general, i.e., that the infinite list of inequalities in Theorem~\ref{thm:general} cannot be replaced by an algorithm.  (This result is not used elsewhere in the paper, and readers who are not interested in decidability questions can safely skip this section.)

\begin{theorem}[Undecidability]\label{thm:undecidable}  Let $n \geq 25$ and $d \geq 3$.  Then there is no algorithm that decides whether a given homogeneous polynomial of degree $d$ in $n$ variables with rational coefficients lies in $\Vnd{n}{d}$.  More precisely, the halting problem can be reduced (by a computable many-one reduction) to the problem of non-membership in $\Vnd{n}{d}$, which is recursively enumerable.
\end{theorem}

To prove Theorem~\ref{thm:undecidable}, we will construct plane convex sets $B$ and $C$ from a given Turing machine and input, in such a way that $B$ is a summand of $C$ if and only if the machine does not halt.  Such a relation can be detected by a volume polynomial, thanks to the following observation.

\begin{lemma}[Detecting summands]\label{lem:summand}  Let $F$ be a volume polynomial, let $b, c$ be two of its variables, and let $G$ be the polynomial obtained from $F$ by replacing $b$ with $b - c$.  Then $G$ is a volume polynomial if and only if $F$ has a realisation in which the set corresponding to $b$ is a summand of the set corresponding to $c$.
\end{lemma}

\begin{proof}  If $F$ has a realisation in which the sets $B, C$ corresponding to $b, c$ satisfy $C = B + D$, then $bB + cC = (b+c) B + cD$, and thus $G$ is realised by the tuple in which $C$ is replaced by $D$.  Conversely, if $G$ is realised by a tuple containing sets $B, D$ for the variables $b, c$, then $F$ is realised by the tuple in which $D$ is replaced by $B + D$ (by the substitution operation from Section~\ref{sec:prelim}).
\end{proof}

We now describe the sets $B$ and $C$.  They will encode an instance of Post's correspondence problem \cite{post}, which is a well-known undecidable problem about words that is sometimes used in proofs of this kind (see e.g.\ \cite{paterson,rote}).  In Post's problem, one is given finitely many pairs of binary words (we will only need four pairs $(U_1,V_1),\dots,(U_4,V_4)$), and asks whether there is a non-empty word $w = a_1 \cdots a_k$ in the alphabet $\{1,2,3,4\}$ for which $U_w := U_{a_1} \cdots U_{a_k}$ and $V_w := V_{a_1} \cdots V_{a_k}$ are the same word.  Such a word $w$ is called a \emph{match}.  Given a Turing machine and an input, it is possible to compute four pairs that have a match if and only if the machine halts \cite[proof of Theorem 1]{hs}.  We will fix these four pairs from now on.

We would like to detect a match using convex sets, and for this we need to turn the condition $U_w = V_w$ into an inequality between numbers.  Let $X_w$ and $Y_w$ be the integers with binary expansions $1U_w$ and $1V_w$ (the extra digit $1$ is there so that initial zeros are not lost).  Then $U_w = V_w$ if and only if $X_w = Y_w$, or equivalently $(X_w - Y_w)^2 < 1$.  To keep track of this, we use the vector
\[ p_w := r^{|w|} \bigl( 1, X_w, Y_w, X_w^2, X_w Y_w, Y_w^2 \bigr) \in \Q^6 \]
(cf.\ \cite[\S\S 2.1--2.3]{rote}), where $|w|$ is the length of $w$ and $r > 0$ is a small rational number that we will choose in a moment.  In terms of $p_w$, the condition $(X_w - Y_w)^2 < 1$ becomes
\begin{equation}\label{match}
 (p_w)_1 + 2 (p_w)_5 > (p_w)_4 + (p_w)_6.
\end{equation}
The advantage of working with $p_w$ is that it is easy to update.  If we append a letter $a$ to $w$, then $X_w$ becomes $2^{|U_a|} X_w + [U_a]$, where $[U_a]$ is the integer with binary expansion $U_a$, and similarly for $Y_w$.  It follows that
\begin{equation}\label{recur}
 p_{wa} = A_a p_w
\end{equation}
for some $6 \times 6$ matrices $A_1,\dots,A_4$ whose entries are $r$ times non-negative integers.  We choose $r$ small enough that every row of $A := A_1 + \dots + A_4$ sums to at most $\frac{1}{2}$.

Next, we turn the vectors $p_w$ into convex sets.  We would like each word $w$ to have its own edge direction, and for this we let $s_w \in [0,1)$ be the number with base $5$ expansion $0.a_k \cdots a_1$, so that $s_\emptyset = 0$ and $s_{wa} = (s_w + a)/5$.  (Different words give different numbers, since the letters are non-zero.)  We work in the plane with coordinates $(x,t)$, and write $E_s := [0,(s,1)]$ for the segment from the origin to the point $(s,1)$.  We then define
\[ K_j := \sum_{w \neq \emptyset} (p_w)_j\, E_{s_w} \quad (1 \leq j \leq 6), \qquad B := K_1 + 2K_5, \qquad C := K_4 + K_6. \]
We refer to the width of a plane convex set in the $t$ direction as its \emph{height}, so that $E_s$ has height one and $K_j$ has an edge of height $(p_w)_j$ for each non-empty word $w$.  These sums converge, since by \eqref{recur} the words of length $k$ contribute a total height of $A^k \one \leq 2^{-k} \one$, where $\one := (1,\dots,1) = p_\emptyset$.

The sets $K_j$ are self-similar in the following sense.  Let $R_a(x,t) := (x + at, 5t)$ for $1 \leq a \leq 4$.  This linear map multiplies heights by $5$ and sends $E_{s_w}$ to $5 E_{s_{wa}}$, so applying $R_a$ corresponds to appending the letter $a$.  It is convenient to write $K$ for the column $(K_1,\dots,K_6)$, and to write $MK$ for the column with entries $\sum_k M_{jk} K_k$ when $M$ is a $6 \times 6$ matrix with non-negative entries (the maps $R_a$ act on each entry of a column).  If we group the words in the definition of $K$ by their last letter and use \eqref{recur}, we get
\begin{equation}\label{selfsim}
 5K = \sum_{a=1}^4 A_a R_a (K + \one E_0),
\end{equation}
where $\one E_0$ is the column with all entries equal to $E_0$ (this term comes from the words of length one).  The next lemma shows that this equation determines the edges of the $K_j$, even if it only holds up to translations.

\begin{lemma}[Self-similar sets]\label{lem:selfsim}  Let $K' = (K'_1,\dots,K'_6)$ be a column of plane convex sets which satisfies \eqref{selfsim} up to translations.  Then for every non-empty word $w$ and every $1 \leq j \leq 6$, the face of $K'_j$ in the direction $(1,-s_w)$ has height $(p_w)_j$.
\end{lemma}

\begin{proof}  Since $\frac{1}{5} R_a E_{s_w} = E_{s_{wa}}$ and $A_a \one = p_a$, we can write \eqref{selfsim} as
\[ K' = \sum_{a=1}^4 p_a E_{s_a} + \frac{1}{5} \sum_{a=1}^4 A_a R_a K' \]
up to translations.  Iterating this identity and using \eqref{recur}, we see that $\sum_{1 \leq |w| \leq k} p_w E_{s_w}$ is a summand of $K'$ for every $k$, and thus the face of $K'_j$ in the direction $(1,-s_w)$ has height at least $(p_w)_j$.  These faces all lie on the right boundary of $K'_j$, so their heights sum to at most the height of $K'_j$.  It therefore suffices to show that $K'_j$ has the same height $\sum_{w \neq \emptyset} (p_w)_j$ as $K_j$.  To see this, take heights in \eqref{selfsim}, which shows that the vector $h'$ of heights of the $K'_j$ satisfies $h' = A(h' + \one)$.  This equation has only one solution (as the rows of $A$ sum to at most $\frac{1}{2}$), and the heights of the $K_j$ satisfy it as well.
\end{proof}

This lemma can be applied as follows.  If $w$ is a match and $K'$ is as in the lemma, then by \eqref{match} the set $K'_1 + 2K'_5$ has a higher face in the direction $(1,-s_w)$ than $K'_4 + K'_6$ does, and thus cannot be a summand of it.  On the other hand, if there is no match, then the numbers $(p_w)_4 + (p_w)_6 - (p_w)_1 - 2(p_w)_5$ are all non-negative, and thus $C = B + D$, where $D$ is the sum of the segments $E_{s_w}$ with these coefficients.

We now set out to construct a cubic volume polynomial whose realisations must satisfy \eqref{selfsim}, in the sense that the sets corresponding to $K_1,\dots,K_6$ satisfy this equation up to translations.  We place one copy of the $(x,t)$-plane in $\R^3$ as the $xz$-plane (via $(x,t) \mapsto (x,0,t)$) and another as the $xy$-plane (via $(x,t) \mapsto (x,t,0)$).  Let $F$ be the volume polynomial of the following $25$ convex sets: the eight sets $K_1,\dots,K_6,B,C$ in the $xz$-plane; a copy $\tilde K_1,\dots,\tilde K_6$ of the sets $K_1,\dots,K_6$ in the $xy$-plane; the three unit segments $[0,e_1]$, $[0,e_2]$, $[0,e_3]$ along the coordinate axes; and the eight segments
\[ S_{a,q} := [0,(-a,-q,1)], \qquad (a,q) \in \{ (0,1), (1,1), (2,1), (3,1), (1,5), (2,5), (3,5), (4,5) \}. \]
The segments $S_{a,q}$ allow us to compare sets in the two planes.  If $L$ is a convex set in the $xz$-plane and $\tilde L$ is a convex set in the $xy$-plane, then the coefficient of $\sigma$ in $|L + \tilde L + \sigma S_{a,q}|$ is the area of the projection of $L + \tilde L$ to the $xy$-plane along $S_{a,q}$.  This projection is the map $(x,y,z) \mapsto (x + az, y + qz)$, so the coefficient is equal to
\begin{equation}\label{project}
 |R_{a,q} L + \tilde L|, \qquad \text{where } R_{a,q}(x,t) := (x + at, qt)
\end{equation}
(with the area computed in the $(x,t)$-plane).  The eight maps $R_{a,q}$ are the identity $R_0 := R_{0,1}$, the maps $R_a = R_{a,5}$, and three shears; these are the maps $R_j^{-1} R_i$ for $0 \leq j \leq i \leq 4$.  Note also that $E_0$ appears in both planes (as $[0,e_3]$ and as $[0,e_2]$).

\begin{proposition}[Rigidity]\label{prop:rigid}  Consider any realisation of $F$, and let $K'_j$, $B'$, $C'$ be the sets corresponding to $K_j$, $B$, $C$.  Then, after a volume-preserving linear map and translations, the sets $K'_j, B', C'$ lie in the $xz$-plane, the column $K' = (K'_1,\dots,K'_6)$ satisfies \eqref{selfsim} up to translations, and $B'$, $C'$ are translates of $K'_1 + 2K'_5$ and $K'_4 + K'_6$ respectively.
\end{proposition}

\begin{proof}  We begin with the eleven segments.  By Lemma~\ref{lem:degree}, the corresponding sets are again segments, and $F$ determines the determinant of any three of them up to sign.  After a volume-preserving linear map, we can assume that the coordinate segments are $[0,e_1]$, $[0,e_2]$, $[0,e_3]$ again.  The determinants with $e_1$ and $e_2$ show that the other eight vectors have third coordinate $\pm 1$, which we can take to be $1$ (reversing the vectors if necessary).  If $v$ and $v'$ are two of these vectors (or one of them and $e_3$), then their determinants with $e_2$ and $e_1$ give the distances between their first coordinates and between their second coordinates.  Thus the eight vectors are $(-a,-q,1)$ as before, after reflecting the first two coordinates if necessary.

Now we turn to the other sets.  By Lemma~\ref{lem:degree}, the sets $K'_j, B', C'$ are two-dimensional and lie in parallel planes.  These planes are parallel to $e_1$ and $e_3$, since otherwise $F$ would contain a monomial that vanishes for the original sets.  After translations, we can thus assume that $K'_j, B', C'$ lie in the $xz$-plane, and similarly that the sets $\tilde K'_j$ corresponding to $\tilde K_j$ lie in the $xy$-plane.  By \eqref{project} for the segment $S_{0,1}$, all of these sets have the same areas and mixed areas as the original ones.  By Lemma~\ref{lem:kernel}, we conclude that $\tilde K'_j$ is a translate of $K'_j$, and that $B'$, $C'$ are translates of $K'_1 + 2K'_5$ and $K'_4 + K'_6$.

Finally, we prove \eqref{selfsim}.  Each row of this equation is a linear relation between the sets $R_i X$, where $0 \leq i \leq 4$ and $X$ is one of $K_1,\dots,K_6,E_0$.  By Lemma~\ref{lem:kernel}, it suffices to show that the mixed areas of these sets do not change if we replace each $K_l$ by $K'_l$.  For $j \leq i$, the mixed area of $R_i X$ and $R_j Y$ is a constant multiple of the mixed area of $R_j^{-1} R_i X$ and $Y$.  Since $R_j^{-1} R_i$ is one of the eight maps $R_{a,q}$, this mixed area is determined by $F$, using \eqref{project} for the segment $S_{a,q}$.
\end{proof}

\begin{lemma}[Computability]\label{lem:compute}  The coefficients of $F$ are rational, and can be computed from the words $U_a, V_a$.
\end{lemma}

\begin{proof}  Each of the $25$ sets is a (possibly infinite) sum of weighted segments $[0,v]$, where the last two coordinates of $v$ are integers that depend only on the set, and the first coordinate is either an integer or one of the slopes $s_w$.  By multilinearity and continuity, each coefficient $c_\alpha$ of $F$ is $1/\alpha!$ times a sum over ordered triples of such segments of the product of the weights, times the absolute value of the determinant of the three vectors.  Expanding this determinant along the first coordinates, we see that it suffices to compute the sums
\[ T_m := \sum_{w_1,w_2,w_3} \pi_1(w_1)\, \pi_2(w_2)\, \pi_3(w_3)\, \bigl| m + u_1 s_{w_1} + u_2 s_{w_2} + u_3 s_{w_3} \bigr| \]
for integers $m, u_1, u_2, u_3$, where each $\pi_i$ is either one of the six weights $w \mapsto (p_w)_j$ on the non-empty words, or the trivial weight that equals $1$ on the empty word and vanishes elsewhere (which accounts for the segments).  Let $N := |u_1| + |u_2| + |u_3|$.  Since the slopes lie in $[0,1]$, the absolute value can be removed when $|m| \geq N$, and in this case $T_m$ is easily computed from \eqref{recur}.  Thus we can assume that $|m| < N$.  We now write each non-empty word as $w = w'a$, where $a$ is its last letter (and $w'$ may be empty).  Then $s_w = (s_{w'} + a)/5$, and by \eqref{recur} the weights of $w$ are combinations of the weights of $w'$ (including the trivial weight), with coefficients that sum to at most one over all $a$ (the trivial weight is left as it is, with $a = 0$).  After this substitution, the number inside the absolute value becomes $\frac{1}{5} (m' + u_1 s_{w'_1} + u_2 s_{w'_2} + u_3 s_{w'_3})$, where $m' := 5m + u_1 a_1 + u_2 a_2 + u_3 a_3$ is again an integer.  We thus obtain a finite system of linear equations for the unknowns $T_m$ (for $|m| < N$ and all choices of the $\pi_i$).  Each equation expresses one unknown as a known rational number plus a combination of the unknowns, with non-negative coefficients that sum to at most $\frac{1}{5}$.  Such a system has a unique solution, which is rational and can be computed.
\end{proof}

\keepspace{5\baselineskip}
We now have all we need to prove the theorem.

\begin{proof}[Proof of Theorem \ref{thm:undecidable}]  We saw at the end of Section~\ref{sec:general} that non-membership in $\Vnd{n}{d}$ is recursively enumerable.  For the reduction, we first consider the case $n = 25$ and $d = 3$.  Fix a Turing machine and an input, and let $F$ be the polynomial constructed above.  Write $b$ and $c$ for the variables of $F$ that correspond to $B$ and $C$, and let $G$ be the polynomial obtained from $F$ by replacing $b$ with $b - c$.  Then $G$ is a cubic in $25$ variables, and by Lemma~\ref{lem:compute} its coefficients are rational and can be computed from the machine and its input.  We claim that $G$ lies in $\Vnd{25}{3}$ if and only if the machine does not halt, which proves the theorem in this case.

By Lemma~\ref{lem:summand}, $G$ lies in $\Vnd{25}{3}$ if and only if $F$ has a realisation in which the set corresponding to $B$ is a summand of the set corresponding to $C$.  If the machine does not halt, then there is no match, and we have seen that $B$ is then a summand of $C$, so the original realisation has this property.  If the machine halts, then there is a match.  In this case Proposition~\ref{prop:rigid} shows that Lemma~\ref{lem:selfsim} applies to every realisation of $F$ (after a linear map and translations), and we have seen that $K'_1 + 2K'_5$ is then not a summand of $K'_4 + K'_6$.  Thus no realisation has this property, which proves the claim.

For general $n \geq 25$ and $d \geq 3$, we adjoin $n - 25$ further variables that the polynomial does not depend on, and multiply $G$ by $\sigma^{d-3}$, where $\sigma$ is the variable of the segment $S_{0,1}$.  Since $G$ has degree at most one in $\sigma$, Lemma~\ref{lem:power} shows that $\sigma^{d-3} G \in \Vnd{n}{d}$ if and only if $G \in \Vnd{25}{3}$.
\end{proof}

The number $25$ in Theorem~\ref{thm:undecidable} can be reduced to $17$ by a more careful choice of the convex sets (this is the version that has been formalised in~\cite{lean}), but we have chosen to present the simpler construction here.  It would be interesting to have an answer to the following question:

\begin{question}\label{q:least}  What is the least $n$ for which membership in $\Vnd{n}{3}$ is undecidable?
\end{question}

By Theorem~\ref{thm:shephard} and~\cite{lean}, this number lies somewhere between $3$ and $17$.

\vspace{2\baselineskip}
\noindent\emph{Acknowledgements.}
The main results of this paper have been formally verified in Lean~4 (see the author's GitHub repository~\cite{lean} for the source code), including all three results in Theorem~\ref{thm:full}.  The Lean formalisation has also been registered with the Palomar registry, see~\cite{palomar}.  It includes Theorem~\ref{thm:gram}, and Theorem~\ref{thm:undecidable} in the larger range $n \geq 17$.

\medskip
This work was developed in collaboration with AI tools.  I first became interested in the Heine--Shephard problem after reading a paper of Averkov, Borger and Soprunov \cite{abs} while exploring applications of methods I developed in earlier work on Minkowski decomposability and realisation spaces of polytopes.  We arrived at the solution presented here gradually, over the course of many unsuccessful attempts to characterise volume polynomials of higher degree.

\enlargethispage{2\baselineskip}
Throughout these investigations, I used GPT-5.6 Sol, GPT-6 Astra and Moonshot Kimi K3 to explore different approaches and to assist me in developing and iteratively refining the proofs.  The Lean~4 formalisation described above was completed with the assistance of GPT-6.2 Astra.

\end{document}